\documentclass[11pt]{article}
\usepackage[T1]{fontenc}
\usepackage[utf8]{inputenc}
\usepackage{lmodern,microtype}
\usepackage[margin=1in]{geometry}
\usepackage{amsmath,amssymb,amsthm,mathtools,mathrsfs}
\usepackage{booktabs,longtable,array,graphicx,xcolor}
\usepackage{tikz}
\usetikzlibrary{arrows.meta}
\usepackage{enumitem}
\usepackage{hyperref}
\hypersetup{colorlinks=true,linkcolor=blue!45!black,citecolor=blue!45!black,urlcolor=blue!45!black,pdfauthor={Yong Li and Xiang Liu},pdftitle={Six-dimensional SU(2) character variety components of Seifert integral homology spheres}}
\definecolor{cutpink}{RGB}{246,203,214}
\newtheorem{theorem}{Theorem}[section]
\newtheorem{proposition}[theorem]{Proposition}
\newtheorem{lemma}[theorem]{Lemma}

\theoremstyle{definition}
\newtheorem{definition}[theorem]{Definition}
\newtheorem{example}[theorem]{Example}

\newcommand{\Z}{\mathbb Z}

\newcommand{\R}{\mathbb R}
\newcommand{\F}{\mathbb F}
\newcommand{\CP}{\mathbb{CP}}
\newcommand{\SU}{\operatorname{SU}}
\newcommand{\SO}{\operatorname{SO}}
\newcommand{\Hom}{\operatorname{Hom}}
\newcommand{\tr}{\operatorname{tr}}

\newcommand{\conv}{\operatorname{conv}}

\newcommand{\Bl}{\operatorname{Bl}}
\newcommand{\rank}{\operatorname{rank}}
\newcommand{\GL}{\operatorname{GL}}
\newcommand{\cone}{\operatorname{cone}}
\newcommand{\cR}{\mathcal R}

\newcommand{\cU}{\mathcal U}

\numberwithin{equation}{section}
\setlist[enumerate]{itemsep=3pt,topsep=5pt}
\title{On the six-dimensional connected components of $\SU(2)$-character\\ varieties of Seifert integral homology spheres}
\author{%
Yong Li\thanks{Yanqi Lake Beijing Institute of Mathematical Sciences and
Applications, Beijing, China. Email: \texttt{liyong@bimsa.cn}.}
\and
Xiang Liu\thanks{Hebei Normal University, Shijiazhuang, China.
Email: \texttt{nz\_liu1989@163.com}.}}
\date{}
\usepackage{capt-of,placeins}

\begin{document}
\maketitle
\begin{abstract}
We classify all the $6$-dimensional connected components of $\SU(2)$-character varieties of Seifert integral homology spheres. We prove that every such component admits a symplectic form and an effective Hamiltonian $T^3$-action, whose moment polytope is Delzant. By considering the normal fans, we obtain exactly $27$ diffeomorphism types. Apart from \(\CP^3\), these manifolds arise from the \(4\)-dimensional components via projective bundles and point blow-ups.
\end{abstract}

\section{Introduction}\label{sec:introduction}
Let $Y=\Sigma(p_1,\ldots,p_r)$ be a Seifert integral homology
sphere, where the $p_j\ge2$ are pairwise coprime and
$p_2,\ldots,p_r$ are odd. We study the $6$-dimensional connected components of the $\SU(2)$-character variety 
\[
 \cR(Y)=\Hom(\pi_1(Y),\SU(2))/\SU(2).
\]
Inspired by the Casson invariant, Fintushel--Stern \cite{FS} use the instanton Floer homology to prove that every connected component of $\cR(Y)$ is a smooth closed manifold of even dimension, and identify the $2$-dimensional ones with $S^2$.
By analyzing closed $5$-linkages in $S^3$,
Kirk and Klassen \cite[Theorem~4.1]{KK} classified the
$4$-dimensional components up to homeomorphism.
The seven homeomorphism types are represented by
\[
 S^2\times S^2,\qquad
 \CP^2\#j\,\overline{\CP}^{\,2}
 \quad(0\le j\le5),
\]
where $\#$ denotes connected sum and $\overline{\CP}^{\,2}$
is $\CP^2$ with the opposite orientation.
The algebraic description of Bauer and Okonek
\cite[Theorem~1.4 and Corollary~4.4]{BO}
gives the following smooth models for these components
\[
 S_{-1}=\CP^1\times\CP^1,\qquad
 S_j=\Bl_{\mathrm{pt}}^{\,j}\CP^2
 \quad(0\le j\le5).
\]
Here $\Bl_{\mathrm{pt}}^{\,j}X$ denotes $j$ successive
blow-ups at points, with $\Bl_{\mathrm{pt}}^{\,0}X=X$.
For the complex surfaces $S_j$, fixing blow-ups at distinct points of $\CP^2$, only the underlying oriented diffeomorphism types of the models below are intended.
Recall that for a complex $n$-manifold $X$, the blow-up at a point $p$ replaces $p$ by the space of complex lines in $T_p X$, which is isomorphic to $\CP^{n-1}$.
In local coordinates centered at $p$, it is given by
\[
 \Bl_0\mathbb C^n
 =
 \bigl\{(z,[u])\in\mathbb C^n\times\CP^{n-1}:
 z_i u_j=z_j u_i\ \text{for all }i,j\bigr\}.
\]
The projection $(z,[u])\mapsto z$ is a bi-holomorphism away from the exceptional divisor over the origin.
In complex dimension $2$, a point blow-up has the underlying
oriented diffeomorphism type $X\#\overline{\CP}^{\,2}$,
giving the representatives above.

We prove that precisely $27$ diffeomorphism types occur among
all the $6$-dimensional components.
The models other than $\CP^3$ are constructed from
$\mathcal S=\{S_{-1},S_0,\ldots,S_5\}$ in two steps.

First, choose the classes
\[
 \lambda_{-1}=0\in H^2(S_{-1};\Z),\qquad
 \lambda_j=h_j-\sum_{a=1}^{j}e_{j,a}
 \in H^2(S_j;\mathbb Z)
 \quad(0\le j\le5).
\]
Here $h_j$ is the pullback of the positive generator of
$H^2(\CP^2;\mathbb Z)$, and $e_{j,a}$ is the Poincar\'e dual
of the $a$-th exceptional divisor.
Since each $S_j$ is a smooth projective rational surface,
the first Chern class gives an isomorphism
\[
 c_1:\operatorname{Pic}(S_j)
 \xrightarrow{\;\cong\;}H^2(S_j;\mathbb Z),
\]
where $\operatorname{Pic}(S_j)$ is the Picard group of $S_j$.
Thus $\lambda_j$ determines a holomorphic line bundle $L_j$,
unique up to isomorphism, with $c_1(L_j)=\lambda_j$.
Define
\begin{equation}\label{eq:projective-models}
 Z_j=\mathbb P_{S_j}(\mathcal O_{S_j}\oplus L_j)
 \quad(-1\le j\le5),
 \qquad Z_{-2}=\CP^3.
\end{equation}
Here $\mathcal O_S$ denotes the trivial holomorphic line bundle on $S$,
and $\mathbb P_S(E)$ denotes the bundle of $1$-dimensional
complex quotients of the fibers of $E$.
For $-1\le j\le5$, the manifold $Z_j$ is a
$\CP^1$-bundle over $S_j$.
In particular, $L_{-1}$ is trivial and
$Z_{-1}\cong(\CP^1)^3$.

Second, take the point blow-ups
\[
 \Bl_{\mathrm{pt}}^{\,k}Z_j,
 \qquad
 0\le k\le
 \begin{cases}
  4,&j=-1,\\
  5-j,&0\le j\le5.
 \end{cases}
\]
These bounds can be written uniformly as $k\le6-b_2(S_j)$:
the second Betti numbers are $b_2(S_{-1})=2$ and
$b_2(S_j)=j+1$ for $0\le j\le5$, since each point blow-up
adds one generator to $H^2$.
Together with $Z_{-2}=\CP^3$, these models give the
$27$ 
manifolds in the following theorem.

\begin{theorem}\label{thm:main}
Let $Y$ ba a Seifert integral homology sphere. Then every $6$-dimensional connected component $M$ of $\cR(Y)$ has the following properties.
\begin{enumerate}[label=\textup{(\roman*)}]
\item
$M$ admits a symplectic form and an effective Hamiltonian
$T^3$-action;
\item
$M$ is diffeomorphic to exactly one of
\begin{equation}\label{eq:mainlist}
 \CP^3,\qquad
 \Bl_{\mathrm{pt}}^{\,k}Z_j,
 \quad -1\le j\le5,\quad
 0\le k\le6-b_2(S_j).
\end{equation}
\end{enumerate}
These $27$ manifolds are pairwise non-homeomorphic.

Moreover, each $6$-manifold above can occur as a connected component of the $\SU(2)$-character variety of some Seifert integral homology sphere $Y$ with at least six exceptional fibers.
\end{theorem}

The proof proceeds from representation spaces to normal fans and then to smooth manifolds.
Lemma~\ref{lem:remove-central} reduces every $6$-dimensional component to the product-$I$ model $\mathcal M_\alpha$ \eqref{eq:normalized-representation-model}.
Then Theorem~\ref{thm:hamiltonian-structure} constructs an effective Hamiltonian $T^3$-action on $\mathcal M_\alpha$ by quasi-Hamiltonian reduction
\cite{AMM}.
Following the closed-linkage description of \cite{FS, KK},
Proposition~\ref{prop:moment-polytope} gives the image $P_\alpha=B_\alpha\cap\Delta$ of the moment map, which is a Euclidean polytope. 
And Delzant's theorem together with Theorem~\ref{thm:fan-diffeomorphism} reduce the problem to the diffeomorphism types of the toric variety $X_{\Sigma_{P_\alpha}}$ determined by the normal fan of $P_\alpha$.

Theorem~\ref{thm:13ancestral} lists the thirteen ancestral fans,
and Proposition~\ref{prop:closure} shows that every other fan
in the family is obtained from one of them by star subdivisions
at maximal cones.
Using the Wall--Jupp classification \cite{Jupp,Wall},
Proposition~\ref{prop:7} identifies the thirteen associated manifolds
with the seven models $Z_{-2},Z_{-1},Z_1,\ldots,Z_5$ in
\eqref{eq:projective-models}.
Finally, Theorem~\ref{thm:27toric} realizes all allowed point
blow-ups and distinguishes the resulting $27$ types by
their mod-$2$ cohomology rings.
The fan data, changes of basis for the cubic forms and Pontryagin
pairings, and distinguishing invariants are given explicitly. 

\subsection*{Seifert data and representation labels}
We use the normalized label of a representation as in \cite[\S5.1]{AHLMSS}.
Choose Seifert coefficients $p_j, q_j$ satisfying
\begin{equation}\label{eq:seifertdata}
 \left(\prod_{m=1}^rp_m\right)\sum_{j=1}^r\frac{q_j}{p_j}=1,
 \qquad q_1\equiv1\pmod2,\quad q_j\equiv0\pmod2\ (j\ge2).
\end{equation}
Then for the Seifert integral homology sphere $Y=\Sigma(p_1,\ldots,p_r)$, its fundamental group has the presentation 
\begin{equation}\label{eq:presentation}
 \pi_1(Y)=\left\langle h,x_1,\ldots,x_r\ \middle|\
 [h,x_j]=1,\ x_j^{p_j}=h^{q_j},\ x_1\cdots x_r=1\right\rangle.
\end{equation}
An irreducible representation $\rho$ has a unique label
$\underline\ell=(\ell_1,\ldots,\ell_r)$ with
\begin{equation}\label{eq:labels}
 0\le\ell_j\le p_j,\qquad \ell_j\equiv0\pmod2\quad(j\ge2),
\end{equation}
such that
\begin{equation}\label{eq:trace-labels}
 \tr\rho(x_j)=2\cos\frac{\pi\ell_j}{p_j},\qquad
 \rho(h)=(-I)^{\ell_1}.
\end{equation}
Let $\cR_{\underline\ell}(Y)$ be the subset of $\cR(Y)$
defined by \eqref{eq:trace-labels}. Set
\[
 J^{\underline\ell}=\{j:p_j\mid\ell_j\},\qquad
 t_{\underline\ell}=|J^{\underline\ell}|.
\]
Thus $J^{\underline\ell}$ consists of the indices $j$ for which $\rho(x_j)=\pm I$, where $x_j$ is the corresponding generator of $\pi_1(Y)$.
A label satisfying \eqref{eq:labels} and $t_{\underline\ell}\le r-3$
is called \emph{admissible} if, for every subset
$J\subseteq\{1,\ldots,r\}$ of odd number of elements,
\begin{equation}\label{eq:SU2-admissibility}
 \sum_{j\in J}\left(1-\frac{\ell_j}{p_j}\right)
 +\sum_{j\notin J}\frac{\ell_j}{p_j}>1.
\end{equation}

\begin{theorem}[{\cite[Definition~5.1, Theorem~5.1, (5.7) and Remark~5.2]{AHLMSS}}]
\label{thm:AHLMSS-labels}
There exists an irreducible representation
$\rho:\pi_1(Y)\to\SU(2)$ with label $\underline\ell$
if and only if $\underline\ell$ is admissible.
As $\underline\ell$ ranges over the admissible labels,
the spaces $\cR_{\underline\ell}(Y)$ are precisely the connected
components of $\cR(Y)\setminus\{[1]\}$, where $[1]$ denotes
the trivial representation.
Each is a compact smooth manifold of dimension
$2(r-3-t_{\underline\ell})$.
\end{theorem}
In particular, $6$-dimensional connected components satisfy
$r-t_{\underline\ell}=6$. All dimensions below are real unless otherwise specified.

\section{Normalized components and the Hamiltonian action}
\label{sec:symplectic}

\begin{lemma}\label{lem:remove-central}
Let $\underline\ell$ be admissible and $n=r-t_{\underline\ell}$.
Deleting the multiplicities indexed by $J^{\underline\ell}$ gives
$Y'=\Sigma(p'_1,\ldots,p'_n)$.
There is an admissible label $\underline\ell'$ with
$0<\ell'_i<p'_i$ and a diffeomorphism
\[
 \cR_{\underline\ell}(Y)
 \cong
 \cR_{\underline\ell'}(Y').
\]
\end{lemma}

\begin{proof}
Let $j_1<\cdots<j_n$ be the indices outside $J^{\underline\ell}$,
and set $p'_i=p_{j_i}$.
Write $\varepsilon I$ for the product of the deleted central
entries, and define
\[
 \ell'_1=
 \begin{cases}
  \ell_{j_1},&\varepsilon=1,\\
  p'_1-\ell_{j_1},&\varepsilon=-1,
 \end{cases}
 \qquad
 \ell'_i=\ell_{j_i}\quad(2\le i\le n).
\]
These labels satisfy the required bounds and parities.
Indeed, if $\varepsilon=-1$, the image of $x_1$ was deleted, and all remaining multiplicities are odd with even labels.
The map
\[
 (a_1,\ldots,a_r)
 \longmapsto
 (\varepsilon a_{j_1},a_{j_2},\ldots,a_{j_n})
\]
is an equivariant diffeomorphism between the corresponding
spaces of tuples with product $I$.
Its inverse multiplies the first entry by $\varepsilon$
and reinserts the prescribed central entries.
It preserves irreducibility and descends to a diffeomorphism
of the smooth quotients.
The target is nonempty, so $\underline\ell'$ is admissible
by Theorem~\ref{thm:AHLMSS-labels}.
\end{proof}

Now fix a $6$-dimensional component
$M=\cR_{\underline\ell}(Y)$.
Since $r-t_{\underline\ell}=6$,
Lemma~\ref{lem:remove-central} identifies $M$ with a component
for a Seifert integral homology sphere with six exceptional
fibers and no central generator images.
If the remaining matrices have product $-I$, the sign change
in the lemma replaces the first matrix by its negative and
the corresponding label by its complement in the multiplicity.
The normalized product is therefore $I$.

Relabel the reduced and normalized data as
$p_1,\ldots,p_6$ and $\ell_1,\ldots,\ell_6$.
These labels are admissible and satisfy $0<\ell_i<p_i$.
Set
\begin{equation}\label{eq:alphafromell}
 \alpha_i=\frac{\pi\ell_i}{p_i},
 \qquad
 \mathcal C_{\alpha_i}
 =\{g\in\SU(2):\tr g=2\cos\alpha_i\}.
\end{equation}
Evaluation on the generators identifies the normalized component
with
\begin{equation}\label{eq:normalized-representation-model}
 \mathcal M_\alpha=
 \left\{(g_1,\ldots,g_6)\in
 \prod_{i=1}^{6}\mathcal C_{\alpha_i}:
 g_1\cdots g_6=I\right\}/\SU(2),
\end{equation}
equipped with its natural smooth quotient structure.
Together with Lemma~\ref{lem:remove-central}, this gives a
diffeomorphism
\[
 D:M\longrightarrow\mathcal M_\alpha.
\]
In particular, $\mathcal M_\alpha$ is a smooth connected closed $6$-manifold.

Write $[g]=[g_1,\ldots,g_6]\in\mathcal M_\alpha$ for the
simultaneous conjugacy class of a representative
$g=(g_1,\ldots,g_6)$.
For $1\le i\le3$, put
\begin{equation}\label{eq:pair-data}
 A_i(g)=g_{2i-1}g_{2i},
 \qquad
 \theta_i(g)=\arccos\frac{\tr A_i(g)}2.
\end{equation}
The equality $A_i=I$ would imply
$\alpha_{2i-1}=\alpha_{2i}$, whereas $A_i=-I$ would imply
$\alpha_{2i-1}+\alpha_{2i}=\pi$.
Both are excluded by coprimality and $0<\ell_j<p_j$.
Thus $0<\theta_i(g)<\pi$.
For each representative $g$, choose $U_i\in\SU(2)$ such that
\[
 A_i(g)=
 U_i
 \begin{pmatrix}
  e^{\mathrm i\theta_i(g)}&0\\
  0&e^{-\mathrm i\theta_i(g)}
 \end{pmatrix}
 U_i^{-1},
 \qquad i=1,2,3.
\]

Set $T^3=(\R/\Z)^3$.
For $t=(t_1,t_2,t_3)\in T^3$, define $k_i\in\SU(2)$,
up to sign, by
\begin{equation}\label{eq:conjugating-matrices}
 k_i=
 U_i
 \begin{pmatrix}
  e^{\pi\mathrm i t_i}&0\\
  0&e^{-\pi\mathrm i t_i}
 \end{pmatrix}
 U_i^{-1}.
\end{equation}
Here any real representative of $t_i$ may be used.
For a fixed representative, the expression is independent
of the choice of $U_i$.
Changing the representative by an integer $m$ multiplies
$k_i$ by $(-1)^m$, so conjugation by $k_i$ is well defined.
Each $k_i$ commutes with $A_i(g)$.
For $t\in T^3$ and $[g]\in\mathcal M_\alpha$, set
\begin{equation}\label{eq:torus-action}
 \Phi(t,[g])=[g'_1,\ldots,g'_6],
 \qquad
 g'_j=k_i g_j k_i^{-1}
 \quad(j=2i-1,2i,\ 1\le i\le3).
\end{equation}

\begin{theorem}\label{thm:hamiltonian-structure}
\leavevmode
\begin{enumerate}[label=\textup{(\roman*)}]
\item
The manifold $\mathcal M_\alpha$ admits a symplectic
form $\omega_\alpha$ for which $\Phi$ defines an
effective Hamiltonian $T^3$-action with moment map
\begin{equation}\label{eq:moment-map}
 \mu_\alpha:\mathcal M_\alpha\longrightarrow\R^3,
 \qquad
 [g]\longmapsto
 \frac1\pi\bigl(\theta_1(g),\theta_2(g),\theta_3(g)\bigr).
\end{equation}

\item
Every nonempty fiber of $\mu_\alpha$ is a single
$T^3$-orbit. In particular, $\mu_\alpha$ induces
a homeomorphism
\[
 \mathcal M_\alpha/T^3
 \cong \mu_\alpha(\mathcal M_\alpha).
\]
\end{enumerate}
\end{theorem}

\begin{proof}
Let $V_i$ denote the fundamental vector field generated
by the $i$-th circle factor of $T^3$, and let
$\mu_{\alpha,i}=\theta_i/\pi$ be the $i$-th component
of $\mu_\alpha$. We use the sign convention
\[
 \iota_{V_i}\omega_\alpha=\mathrm{d}\mu_{\alpha,i},
 \qquad i=1,2,3.
\]
Put $Q_\alpha=\prod_{j=1}^{6}\mathcal C_{\alpha_j}$ and let
$m:Q_\alpha\to\SU(2)$ be the product map,
$m(g)=g_1\cdots g_6$.
The formulas in \eqref{eq:pair-data} also define $A_i$ and
$\theta_i$ on $Q_\alpha$.
Since $0<\theta_i<\pi$, the matrices
\[
 n_i(g)=
 \frac{A_i(g)-\cos\theta_i(g)I}{\sin\theta_i(g)}
\]
depend smoothly on $g$.
For any real representative of $t_i$,
\eqref{eq:conjugating-matrices} becomes
$k_i=\exp(\pi t_i n_i(g))$.
Each partial conjugation fixes every $A_j$, hence every $n_j$.
The exponential law therefore gives three commuting circle actions.
They preserve $m^{-1}(I)$ and are equivariant under simultaneous
conjugation, so \eqref{eq:torus-action} defines a smooth
$T^3$-action on $\mathcal M_\alpha$.

Equip $\mathfrak{su}(2)$ with the invariant inner product
$\langle X,Y\rangle=-\frac12\tr(XY)$.
By \cite[Proposition~3.1 and Theorem~6.1]{AMM},
$Q_\alpha$ carries a quasi-Hamiltonian fusion form $\Omega$
with group-valued moment map $m$.
A reducible tuple in $m^{-1}(I)$ would give
$\sum_{j=1}^{6}\varepsilon_j\ell_j/p_j\in2\Z$
for some $\varepsilon_j\in\{\pm1\}$.
Multiplying by $\prod_jp_j$ and reducing modulo each $p_j$
contradicts coprimality and $0<\ell_j<p_j$.
Thus every tuple is irreducible and has stabilizer $\{\pm I\}$.
By \cite[Proposition~4.1(3)]{AMM}, $I$ is a regular value of $m$.
Since $\SU(2)/\{\pm I\}$ acts freely,
\cite[Theorem~5.1]{AMM} gives a symplectic form $\omega_0$
on the smooth quotient $\mathcal M_\alpha$.

Group the fusion product into the three pairs, with
quasi-Hamiltonian forms $\Omega_i$.
For the generator $\widetilde V_i$ of
$k_i=\exp(\pi t_i n_i)$, the moment-map identity
\cite[Definition~2.2(B2)]{AMM} gives
\[
 \iota_{\widetilde V_i}\Omega_i
 =\frac{\pi}{2}
 \bigl\langle A_i^{-1}dA_i+dA_iA_i^{-1},n_i\bigr\rangle
 =\pi\mathrm{d}\theta_i.
\]
The last equality follows from
$A_i=\cos\theta_i I+\sin\theta_i n_i$ and
$\langle n_i,n_i\rangle=1$.
This is the torus action described in \cite[Remark~7.2]{AMM}.
Extend $\widetilde V_i$ to $Q_\alpha$ by zero on the other pairs.
The additional fusion terms are pulled back from the pair
products $A_j$, all of which $\widetilde V_i$ fixes.
Their contractions therefore vanish.
Hamiltonian dynamics descends under reduction
\cite[Remark~5.3]{AMM}, so the induced generator $V_i$ satisfies
$\iota_{V_i}\omega_0=\pi\mathrm{d}\theta_i$.
Set
\[
 \omega_\alpha=\frac{1}{\pi^2}\omega_0.
\]
Then $\iota_{V_i}\omega_\alpha=\mathrm{d}(\theta_i/\pi)$.
Since the functions $\theta_i$ are $T^3$-invariant,
the action is Hamiltonian with moment map
\eqref{eq:moment-map}.

It remains to establish the effectiveness of the
action in \textup{(i)}.
For this purpose, we first prove the fiber assertion
in \textup{(ii)}, namely,
\[
 \mu_\alpha^{-1}\bigl(\mu_\alpha([g])\bigr) =T^3\cdot[g]
 \qquad\text{for every }[g]\in\mathcal M_\alpha.
\]
The inclusion $\mu_\alpha^{-1}\bigl(\mu_\alpha([g])\bigr)\supseteq T^3\cdot[g]$ follows from $T^3$-invariance.
For the reverse inclusion, take
$[g']\in\mu_\alpha^{-1}(\mu_\alpha([g]))$.
The corresponding triples of pair products have the same
traces and product $I$, hence are simultaneously conjugate
in $\SU(2)$: the trace of $A_1A_2=A_3^{-1}$ fixes
$\langle n_1,n_2\rangle$, and this determines the conjugacy
class of the ordered pair $(n_1,n_2)$.
We may therefore choose representatives with
$A_i(g')=A_i(g)$ for all $i$.
For fixed $A_i$, its factorizations in
$\mathcal C_{\alpha_{2i-1}}\times\mathcal C_{\alpha_{2i}}$
form a circle or a point, on which its centralizer acts
transitively by conjugation.
These conjugations are precisely those parametrized by $k_i$.
Thus $[g']=\Phi(t,[g])$ for some $t\in T^3$,
which proves the reverse inclusion.

We now return to \textup{(i)}.
Let $d$ be the maximal rank of $\mathrm{d}\mu_\alpha$.
At a point of maximal rank, the constant rank theorem
and the Hamiltonian identity give local fiber and orbit
dimensions $6-d$ and $d$, respectively.
Since fibers are orbits, $d=3$.
Choose $[g]$ on a three-dimensional orbit.
Each pair $(g_{2i-1},g_{2i})$ is noncommuting, and the $A_i$
do not all commute; otherwise partial or simultaneous
conjugation would give a circle in the stabilizer.
If $\Phi(t,[g])=[g]$, the simultaneous conjugation realizing
this equality is given by an $h\in\SU(2)$ centralizing all $A_i$,
hence $h=\pm I$.
Each $k_i$ therefore centralizes its noncommuting pair,
so $k_i=\pm I$ and $t_i=0$ in $\R/\Z$.
Thus $[g]$ has trivial stabilizer, and the action is effective. This completes the proof of \textup{(i)}.

To complete the proof of \textup{(ii)}, observe that
the equality of fibers and orbits induces a continuous
bijection
\[
 \mathcal M_\alpha/T^3
 \longrightarrow \mu_\alpha(\mathcal M_\alpha).
\]
Since its source is compact and its target is Hausdorff,
this map is a homeomorphism.
\end{proof}

Transport the structures of
Theorem~\ref{thm:hamiltonian-structure} to the original
component along $D:M\to\mathcal M_\alpha$:
\[
 \begin{gathered}
  \omega_M=D^*\omega_\alpha,
  \qquad
  \mu_M=\mu_\alpha\circ D,\\
  \Phi_M(t,x)=D^{-1}\bigl(\Phi(t,D(x))\bigr),
  \qquad t\in T^3,\quad x\in M.
 \end{gathered}
\]
Then $D$ is a $T^3$-equivariant symplectomorphism satisfying
$\mu_\alpha\circ D=\mu_M$.
In particular, $\Phi_M$ is effective and Hamiltonian
with moment map $\mu_M$.
This proves Theorem~\ref{thm:main}\textup{(i)}.

Since $\mathcal M_\alpha$ is compact and connected and
$\dim\mathcal M_\alpha=2\dim T^3=6$,
both $M$ and $\mathcal M_\alpha$ are symplectic toric manifolds.
The hypotheses of Delzant's theorem are therefore satisfied.
In the next section, we describe these structures in the
closed-linkage model and identify the common image of their moment maps,
before applying Delzant's theorem as stated in
Theorem~\ref{thm:delzant}.

\section{Closed linkages and the moment polytope}\label{sec:linkages}

Identify $\SU(2)$ with the unit quaternions $S^3$, with distance
$d(u,v)=\arccos(\frac12\tr(u^{-1}v))$, and put
$\lambda_i=\alpha_i/\pi$. Following \cite[Definition~2.1]{KK},
we describe closed linkages by their vertices.
A \emph{closed $6$-linkage} with lengths $\alpha_1,\ldots,\alpha_6$
is a tuple $(z_0,\ldots,z_6)$ with $z_6=z_0$ and
$d(z_{i-1},z_i)=\alpha_i$. Its \emph{struts} are the oriented
minimizing geodesic arcs from $z_{i-1}$ to $z_i$.
Self-intersections are allowed, and the triangles used below
may be degenerate. The closed $6$-linkage space is
\begin{equation}\label{eq:linkage-space}
 \mathcal L_\alpha=
 \{(z_0,\ldots,z_5)\in(S^3)^6:
 d(z_{i-1},z_i)=\alpha_i,\ 1\le i\le6\}
 /\operatorname{Isom}^{+}(S^3),\qquad z_6=z_0.
\end{equation}

\begin{proposition}\label{prop:linkage-diffeomorphism}
The map
\[
 F:\mathcal M_\alpha\longrightarrow\mathcal L_\alpha,\qquad
 [g_1,\ldots,g_6]\longmapsto[I,g_1,g_1g_2,\ldots,g_1\cdots g_5]
\]
is a diffeomorphism.
\end{proposition}
\begin{proof}
Every orientation-preserving isometry of $S^3$ is of the form $z\mapsto azb^{-1}$.
Fixing $z_0=I$ gives the convention of \cite[Definition~2.1]{KK};
the remaining action is conjugation.
The inverse is $g_i=z_{i-1}^{-1}z_i$; both maps are smooth and
equivariant before passing to the corresponding smooth quotients.
See also \cite[Lemma~2.1 and the paragraph following it]{Treloar}.
\end{proof}

\begin{figure}[htbp]
\centering
\begin{tikzpicture}[
  scale=1.05,
  line cap=round,
  line join=round,
  edge/.style={line width=1pt},
  diagonal/.style={draw=red!75!black,line width=1.2pt},
  bending/.style={
    draw=blue!65!black,
    line width=.9pt,
    -{Stealth[length=2.2mm,width=1.5mm]}
  },
  length label/.style={fill=white,inner sep=2pt},
  every node/.style={font=\small}
]

\coordinate (v0) at ( 0.00, 3.00);
\coordinate (v2) at ( 2.35,-1.20);
\coordinate (v4) at (-2.35,-1.20);

\coordinate (v1) at ( 2.230, 1.315);
\coordinate (v3) at ( 0.000,-2.355);
\coordinate (v5) at (-2.230, 1.315);

\draw[edge] (v0) --
  node[above right=3pt] {$\lambda_1$} (v1);
\draw[edge] (v1) --
  node[right=5pt] {$\lambda_2$} (v2);
\draw[edge] (v2) --
  node[below right=3pt] {$\lambda_3$} (v3);
\draw[edge] (v3) --
  node[below left=3pt] {$\lambda_4$} (v4);
\draw[edge] (v4) --
  node[left=5pt] {$\lambda_5$} (v5);
\draw[edge] (v5) --
  node[above left=3pt] {$\lambda_6$} (v0);

\draw[diagonal] (v0) -- (v2) -- (v4) -- cycle;

\begin{scope}[shift={(v1)},rotate=29.23]
  \draw[bending,preaction={draw=white,line width=3pt}]
    (0,0) arc[
      start angle=0,end angle=300,
      x radius=1.123,y radius=.385
    ];
\end{scope}

\begin{scope}[shift={(v3)},rotate=-90]
  \draw[bending,preaction={draw=white,line width=3pt}]
    (0,0) arc[
      start angle=0,end angle=300,
      x radius=1.155,y radius=.406
    ];
\end{scope}

\begin{scope}[shift={(v5)},rotate=150.77]
  \draw[bending,preaction={draw=white,line width=3pt}]
    (0,0) arc[
      start angle=0,end angle=300,
      x radius=1.123,y radius=.385
    ];
\end{scope}

\node[text=blue!65!black,fill=white,inner sep=1pt]
  at (1.65,.20) {$T_1$};
\node[text=blue!65!black,fill=white,inner sep=1pt]
  at (.78,-1.55) {$T_2$};
\node[text=blue!65!black,fill=white,inner sep=1pt]
  at (-1.65,.20) {$T_3$};

\path (v0) -- node[
  pos=.30,length label,text=red!75!black
] {$x$} (v2);
\path (v2) -- node[
  pos=.72,length label,text=red!75!black
] {$y$} (v4);
\path (v4) -- node[
  pos=.70,length label,text=red!75!black
] {$z$} (v0);

\foreach \j in {0,...,5}
  \fill (v\j) circle[radius=2.5pt];

\node[above=7pt]       at (v0) {$z_0=z_6$};
\node[above right=5pt] at (v1) {$z_1$};
\node[below right=5pt] at (v2) {$z_2$};
\node[below=7pt]       at (v3) {$z_3$};
\node[below left=5pt]  at (v4) {$z_4$};
\node[above left=5pt]  at (v5) {$z_5$};

\end{tikzpicture}
\caption{The closed $6$-linkage
$[I,g_1,g_1g_2,\ldots,g_1\cdots g_5]$
associated with $[g_1,\ldots,g_6]\in\mathcal M_\alpha$.
All length labels $\lambda_i=\frac{\alpha_i}{\pi}$ are normalized by $\pi$.
The strut from $z_{i-1}$ to $z_i$ has normalized length
$\lambda_i=\alpha_i/\pi=\pi^{-1}\arccos(\tr(g_i)/2)$.
The circle $T_i$ rotates $z_{2i-1}$ about the corresponding
red diagonal while fixing the other vertices.
The arrows represent increasing $t_i$, with direction determined
by the action in Theorem~\ref{thm:hamiltonian-structure}.}
\label{fig:closed-linkage}
\end{figure}
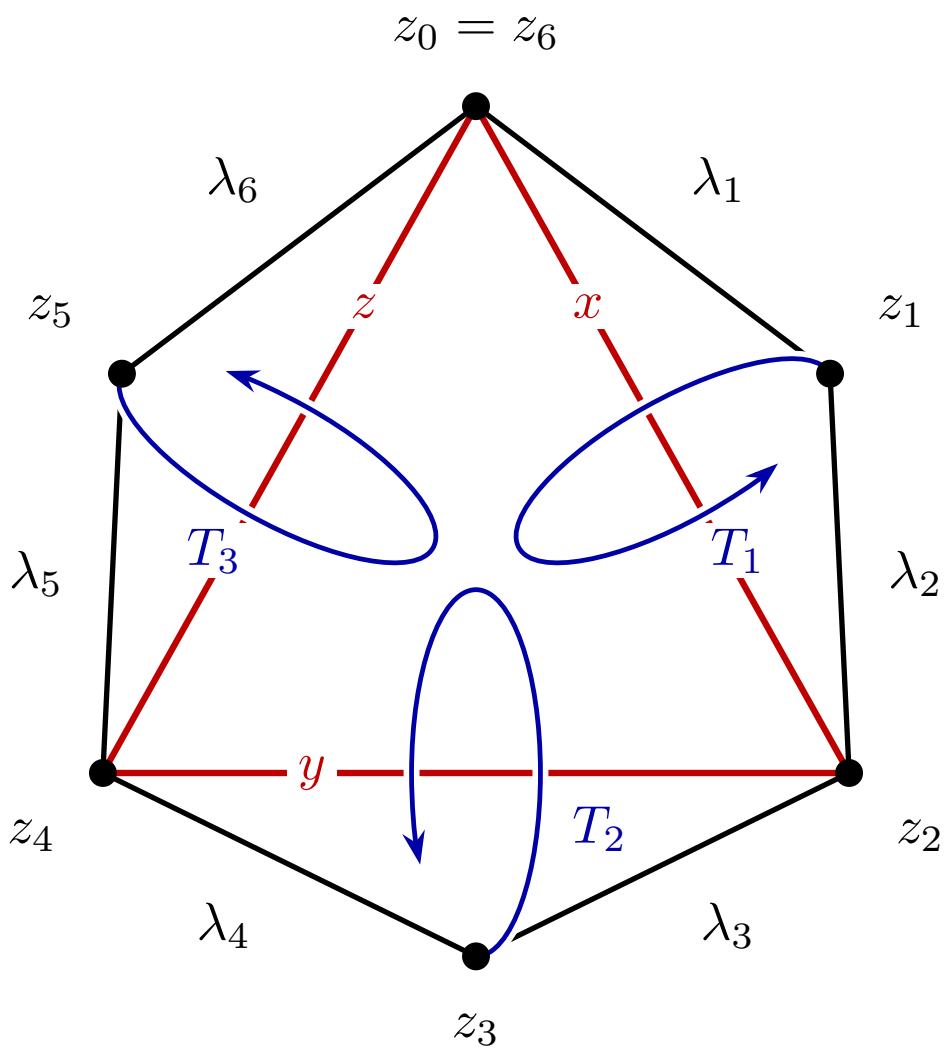

Transport the $T^3$-action and symplectic form along $F$.
The resulting form is $\omega_{\mathcal L}=(F^{-1})^*\omega_\alpha$,
and the moment map is
$\mu_{\mathcal L}=\mu_\alpha\circ F^{-1}:\mathcal L_\alpha\to\R^3$.
It assigns to each linkage the lengths of its three diagonals
joining $z_0,z_2,z_4$, normalized by $\pi$:
\begin{equation}\label{eq:diagonal-coordinates}
 \mu_{\mathcal L}(z_0,\ldots,z_5)=(x,y,z),\qquad
 x=\frac{d(z_0,z_2)}\pi,\quad
 y=\frac{d(z_2,z_4)}\pi,\quad
 z=\frac{d(z_4,z_0)}\pi.
\end{equation}
The $i$-th circle acts by rotating $z_{2i-1}$ about the great
circle through $z_{2i-2},z_{2i}$ while fixing the other vertices.
The rotation angle is $2\pi t_i$, with direction determined by
Theorem~\ref{thm:hamiltonian-structure}.
The diagonal endpoints are neither equal nor antipodal, so these
circle actions are defined on all of $\mathcal L_\alpha$.
Following \cite[\S1]{Treloar}, we call these rotations
\emph{bending flows} (see Figure~\ref{fig:closed-linkage}).

Set
\begin{equation}\label{eq:diagonal-bounds}
 a_i=|\lambda_{2i-1}-\lambda_{2i}|,\qquad
 b_i=\min\{\lambda_{2i-1}+\lambda_{2i},
                 2-\lambda_{2i-1}-\lambda_{2i}\}.
\end{equation}
Pairwise coprimality and $0<\ell_s<p_s$ give $0<a_i<b_i<1$.

\begin{proposition}\label{prop:moment-polytope}
The image $P_\alpha=\mu_{\mathcal L}(\mathcal L_\alpha)$
of the moment map is given by
\begin{equation}\label{eq:ten-inequalities}
 \begin{gathered}
 a_1\le x\le b_1,\qquad a_2\le y\le b_2,\qquad a_3\le z\le b_3,\\
 x+y-z\ge0,\quad x-y+z\ge0,\quad -x+y+z\ge0,\quad x+y+z\le2.
 \end{gathered}
\end{equation}
Moreover, $\mu_{\mathcal L}$ induces a homeomorphism
$\mathcal L_\alpha/T^3\cong P_\alpha$.
\end{proposition}
\begin{proof}
The spherical law of cosines shows that a possibly degenerate
spherical triangle with lengths $u,v,w\in(0,\pi)$ exists precisely when
$|u-v|\le w\le\min\{u+v,2\pi-u-v\}$.
Applied to the three outer triangles, this gives the box bounds;
the central triangle gives the other four inequalities.
Conversely, these inequalities allow the three outer triangles to
be attached to a central triangle with lengths $\pi x,\pi y,\pi z$.
Thus the image is $P_\alpha$. The fiber assertion proved in
Theorem~\ref{thm:hamiltonian-structure}, together with compactness,
gives the orbit-space homeomorphism.
\end{proof}

Equivalently,
\begin{equation}\label{eq:box-tetrahedron}
 P_\alpha=B_\alpha\cap\Delta,\qquad
 B_\alpha=\prod_{i=1}^3[a_i,b_i],\qquad
 \Delta=\conv\{(0,0,0),(1,1,0),(1,0,1),(0,1,1)\}.
\end{equation}

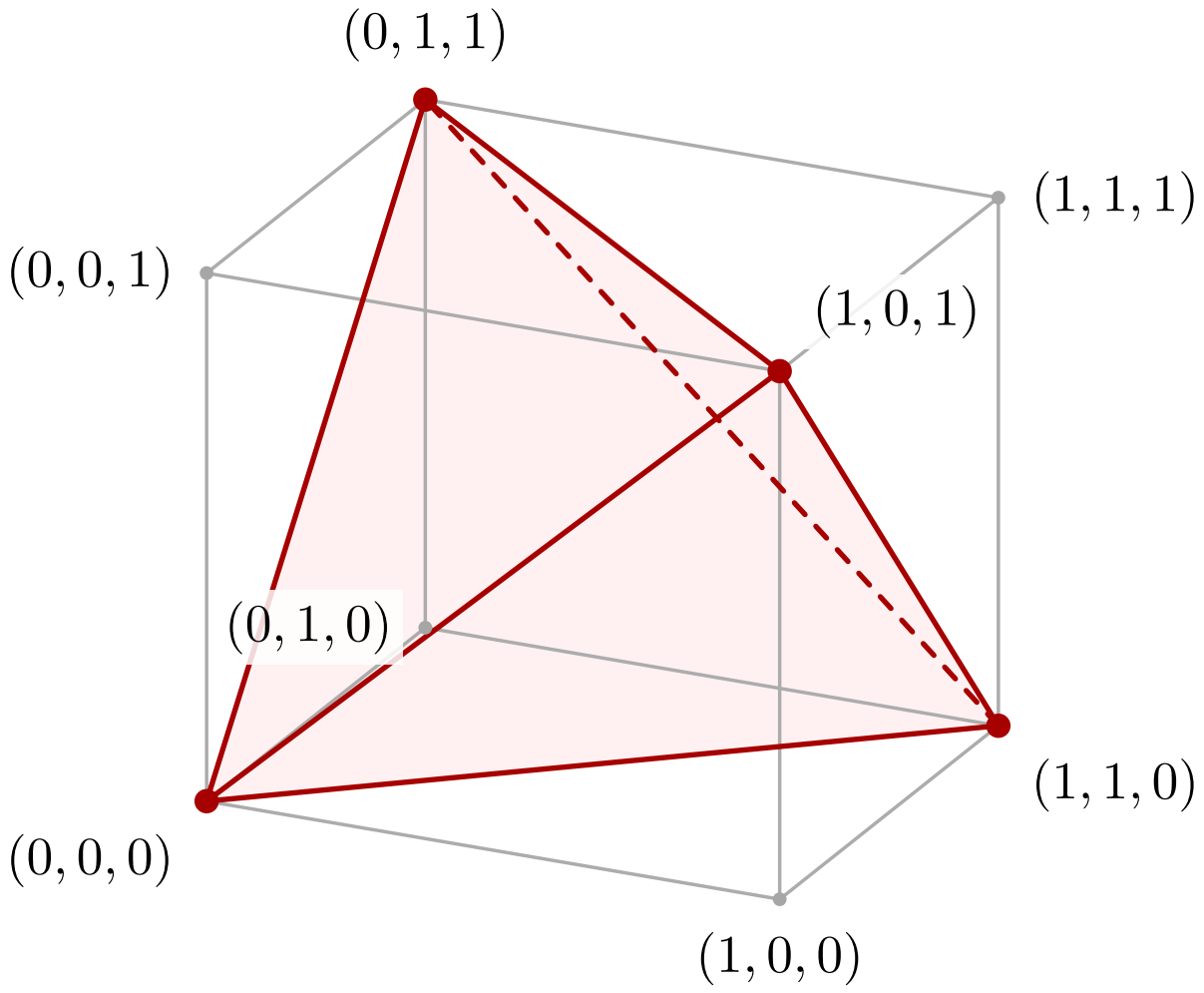
\begin{figure}[htbp]
\centering
\begin{tikzpicture}[
  x={(3.8cm,-.65cm)},
  y={(1.45cm,1.15cm)},
  z={(0cm,3.5cm)},
  line join=round,
  line cap=round,
  cube edge/.style={draw=gray!65,line width=.65pt},
  tetra edge/.style={draw=red!65!black,line width=1pt},
  tetra face/.style={
    fill=pink!55,
    fill opacity=.16,
    draw=none
  },
  vertex label/.style={
    font=\small,
    fill=white,
    fill opacity=.85,
    text opacity=1,
    inner sep=2pt
  }
]

\coordinate (O)   at (0,0,0);
\coordinate (X)   at (1,0,0);
\coordinate (Y)   at (0,1,0);
\coordinate (Z)   at (0,0,1);
\coordinate (XY)  at (1,1,0);
\coordinate (XZ)  at (1,0,1);
\coordinate (YZ)  at (0,1,1);
\coordinate (XYZ) at (1,1,1);

\fill[pink!8] (O) -- (XY) -- (XZ) -- (YZ) -- cycle;

\path[tetra face] (O)  -- (XY) -- (XZ) -- cycle;
\path[tetra face] (O)  -- (XY) -- (YZ) -- cycle;
\path[tetra face] (O)  -- (XZ) -- (YZ) -- cycle;
\path[tetra face] (XY) -- (XZ) -- (YZ) -- cycle;

\draw[cube edge] (O) -- (X) -- (XY) -- (Y) -- cycle;
\draw[cube edge] (Z) -- (XZ) -- (XYZ) -- (YZ) -- cycle;
\draw[cube edge] (O) -- (Z);
\draw[cube edge] (X) -- (XZ);
\draw[cube edge] (Y) -- (YZ);
\draw[cube edge] (XY) -- (XYZ);

\draw[tetra edge] (O) -- (XY) -- (XZ) -- cycle;
\draw[tetra edge] (O) -- (YZ);
\draw[tetra edge, dashed] (XY) -- (YZ);
\draw[tetra edge] (XZ) -- (YZ);

\foreach \v in {X,Y,Z,XYZ}
  \fill[gray!70] (\v) circle[radius=1.3pt];

\foreach \v in {O,XY,XZ,YZ}
  \fill[red!65!black] (\v) circle[radius=2.3pt];

\node[vertex label,below left=4pt]  at (O)  {$(0,0,0)$};
\node[vertex label,below right=4pt] at (XY) {$(1,1,0)$};
\node[vertex label,above right=4pt]  at (XZ) {$(1,0,1)$};
\node[vertex label,above=5pt]       at (YZ) {$(0,1,1)$};

\node[vertex label,below=4pt] at (X)   {$(1,0,0)$};
\node[vertex label,left=4pt]  at (Y)   {$(0,1,0)$};
\node[vertex label,left=4pt]  at (Z)   {$(0,0,1)$};
\node[vertex label,right=4pt] at (XYZ) {$(1,1,1)$};

\end{tikzpicture}
\caption{The tetrahedron
$\Delta=\operatorname{conv}\{(0,0,0),(1,1,0),(1,0,1),(0,1,1)\}$
inside the unit cube $[0,1]^3$.}
\label{fig:tetrahedron}
\end{figure}

The tetrahedron $\Delta$ is shown in Figure~\ref{fig:tetrahedron}.
Following \cite[\S27.1]{CdS}, we call
$P_\alpha=\mu_{\mathcal L}(\mathcal L_\alpha)$ the
\emph{moment polytope} of $\mathcal L_\alpha$.
The following theorem of Delzant reduces our classification
problem to the study of these moment polytopes and their
associated symplectic toric manifolds.
\begin{theorem}[Delzant {\cite[Theorem~28.2]{CdS}}]\label{thm:delzant}
For a compact connected symplectic $2n$-manifold with an effective
Hamiltonian $(\R/\Z)^n$-action, the image of the moment map is a
Delzant polytope. Conversely, every Delzant polytope $P$ determines such
a manifold $(X_P,\omega_P,\mu_P)$ uniquely up to equivariant
symplectomorphism preserving the moment maps.
\end{theorem}

By Theorem~\ref{thm:hamiltonian-structure} and
Proposition~\ref{prop:linkage-diffeomorphism},
$(\mathcal L_\alpha,\omega_{\mathcal L})$ is a compact connected
six-dimensional symplectic manifold with an effective Hamiltonian
$T^3$-action and moment map $\mu_{\mathcal L}$.
Theorem~\ref{thm:delzant} first shows that $P_\alpha$ is a
three-dimensional Delzant polytope. Its existence and uniqueness
statement then gives a $T^3$-equivariant symplectomorphism
$\Psi:\mathcal L_\alpha\longrightarrow X_{P_\alpha}$
preserving the moment maps.
Consequently, every arrow in
\[
 (M,\omega_M)\xrightarrow{\ D\ }
 (\mathcal M_\alpha,\omega_\alpha)\xrightarrow{\ F\ }
 (\mathcal L_\alpha,\omega_{\mathcal L})
 \xrightarrow{\ \Psi\ }(X_{P_\alpha},\omega_{P_\alpha})
\]
is an equivariant symplectomorphism.
Thus the diffeomorphism classification of the original components
reduces to that of the underlying smooth manifolds $X_{P_\alpha}$.

It remains to prove that precisely $27$ diffeomorphism types occur
as the pairwise coprime multiplicities $p_1,\ldots,p_6$ and
admissible labels $\underline\ell$ with $0<\ell_i<p_i$ vary.
For $\alpha_i=\pi\ell_i/p_i$, these data determine
$B_\alpha=\prod_{i=1}^3[a_i,b_i]\subset[0,1]^3$
through \eqref{eq:diagonal-bounds}.
Equivalently, we study the intersections
$P_\alpha=B_\alpha\cap\Delta$ as the position and size of
$B_\alpha$ vary over the boxes arising from these data.
The strategy is to analyze the normal fans of these polytopes
and ultimately show that the associated toric manifolds
$X_{P_\alpha}$ realize precisely $27$ diffeomorphism types.

\section{Delzant polytopes and normal fans}\label{sec:normal-fans}
Following \cite[\S28.1]{CdS} and
\cite[Chapters~5--6]{CdSToric}, we recall the definitions and
results on Delzant polytopes and normal fans needed below.
We refer the reader to these sources for further details
and proofs.

\subsection{Delzant polytopes}

Let $N=\Z^3$ and $N_\R=N\otimes_\Z\R$.
We regard polytopes as subsets of the dual space $N_\R^*$,
identified with $\R^3$ by the standard coordinates.
All polytopes below are compact, convex, and of dimension $3$.

A nonempty \emph{face} of a polytope is the set on which a
linear functional attains its minimum.
Faces of dimensions $0,1$ and $2$ are called
\emph{vertices}, \emph{edges}, and \emph{facets}, respectively.

\begin{definition}\label{def:simple-polytope}
A $3$-dimensional polytope is \emph{simple} if exactly three
facets meet at each vertex.
\end{definition}

A nonzero vector $u\in N$ is \emph{primitive} if it is not
an integer multiple $kv$ with $v\in N$ and $k\in \mathbb{Z}_{>1}$.
Suppose that each facet $F_j$ of $P$ has a primitive integral
inward normal $u_j$.
Then $P$ can be written as
\begin{equation}\label{eq:facet-presentation}
 P=\{\xi\in N_\R^*:
       \langle\xi,u_j\rangle\ge h_j,\ 1\le j\le m\},
 \qquad
 F_j=P\cap\{\langle\xi,u_j\rangle=h_j\}.
\end{equation}
Here $F_1,\ldots,F_m$ are the facets of $P$, listed without
repetition, and
\[
 h_j=\min_{\xi\in P}\langle\xi,u_j\rangle
\]
is the support constant of the facet $F_j$.

\begin{definition}\label{def:delzant-polytope}
A polytope $P$ is \emph{Delzant} if it is simple, has primitive
integral inward facet normals, and the three normals at every
vertex form a $\Z$-basis of $N$.
Thus, if $F_a,F_b,F_c$ meet at a vertex, then
\[
 |\det(u_a,u_b,u_c)|=1.
\]
\end{definition}

This is the facet-normal formulation of
\cite[Definition~28.1]{CdS}.

\subsection{Normal fans}

For $v_1,\ldots,v_s\in N_\R$, put
\[
 \sigma=\cone(v_1,\ldots,v_s)
 =\left\{\sum_{i=1}^s c_i v_i:c_i\in\R_{\ge0}\right\}.
\]
The cone $\sigma$ is \emph{rational} if its generators
can be chosen in $N$, \emph{strongly convex} if
$\sigma\cap(-\sigma)=\{0\}$, and \emph{smooth} if it is
generated by part of a $\Z$-basis of $N$.
A face of $\sigma$ is the intersection of $\sigma$ with
the zero set of a linear functional nonnegative on $\sigma$.

\begin{definition}\label{def:fan}
A \emph{fan} in $N_\R$ is a finite collection $\Sigma$ of
strongly convex rational polyhedral cones such that every
face of a cone belongs to $\Sigma$, and the intersection
of any two cones is a face of each.
The fan is \emph{complete} if its cones cover $N_\R$, and
\emph{smooth} if every cone is smooth.

A $1$-dimensional cone of $\Sigma$ is called a \emph{ray}.
Each ray has a unique primitive generator in $N$.
A cone $\sigma\in\Sigma$ is \emph{maximal} if no other
cone of $\Sigma$ properly contains it.
\end{definition}

A $3$-dimensional cone
$\sigma=\cone(u_1,u_2,u_3)$, where $u_1,u_2,u_3\in N$
are linearly independent primitive vectors, is smooth
if and only if $|\det(u_1,u_2,u_3)|=1$.
These conventions agree with \cite[\S\S5.4--5.5]{CdSToric}.

\begin{definition}\label{def:normal-fan}
Let $P$ be a Delzant polytope with facets $F_1,\ldots,F_m$
and primitive inward normals $u_1,\ldots,u_m$ as in
\eqref{eq:facet-presentation}.
For a nonempty face $G\ne P$, let
$F_{j_1},\ldots,F_{j_k}$ be precisely the facets containing $G$.
Define $\sigma_G=\cone(u_{j_1},\ldots,u_{j_k})$
and set $\sigma_P=\{0\}$.
The \emph{normal fan} of $P$ is the collection
\[
 \Sigma_P=\{\sigma_G:G\text{ is a nonempty face of }P\}.
\]
\end{definition}

\begin{proposition}[{\cite[\S\S5.5,6.4]{CdSToric}}]\label{prop:normal-fan-properties}
The normal fan $\Sigma_P$ of a Delzant polytope is smooth
and complete.
The correspondence $G\mapsto\sigma_G$ is order-reversing, i.e. if $G_1\subseteq G_2$, then
$\sigma_{G_1}\supseteq\sigma_{G_2}$.
It satisfies $\dim\sigma_G=3-\dim G$.
In particular, facets correspond to rays and vertices
correspond to $3$-dimensional maximal cones.
Moreover, $\Sigma_P$ consists of its maximal cones and
all their faces, and is therefore determined by its
maximal cones.
\end{proposition}

\subsection{Dependence on the normal fan}

Two normal fans $\Sigma,\Sigma'$ in $N_\R$ are
\emph{lattice-isomorphic} if
\[
 A\Sigma=\Sigma'
 \qquad\text{for some }A\in\GL(3,\Z),
\]
where $A\Sigma=\{A\sigma:\sigma\in\Sigma\}$.
A smooth complete fan $\Sigma$ determines a smooth compact
toric variety, denoted by $X_\Sigma$, uniquely up to toric
isomorphism.
Since a toric isomorphism is a diffeomorphism,
$\Sigma$ determines the diffeomorphism type of $X_\Sigma$.
For its construction and the correspondence between fans
and toric varieties, see \cite[\S\S5.5--5.6,6.5]{CdSToric}.

On the other hand, by Theorem~\ref{thm:delzant}, each Delzant
polytope $P$ determines a symplectic toric manifold $X_P$,
uniquely up to equivariant symplectomorphism preserving
the moment maps.
Since a symplectomorphism is a diffeomorphism,
$P$ also determines the diffeomorphism type of $X_P$.

The following theorem relates these two constructions
at the level of smooth manifolds.

\begin{theorem}[{\cite[\S1, remark following Theorem~1.5]{HW},
\cite[Theorem~5.6.1]{CdSToric}}]
\label{thm:fan-diffeomorphism}
Let $P$ and $Q$ be Delzant polytopes.
The symplectic toric manifold $X_P$ is diffeomorphic to
the toric variety $X_{\Sigma_P}$.
If the normal fans $\Sigma_P$ and $\Sigma_Q$ are
lattice-isomorphic, then $X_P$ and $X_Q$ are diffeomorphic.
\end{theorem}

By Theorem~\ref{thm:fan-diffeomorphism} and the conclusion
of Section~\ref{sec:linkages}, our classification
reduces to determining the diffeomorphism types of
$X_{\Sigma_P}$ for the polytopes $P=B\cap\Delta$ arising above.
A direct approach would first enumerate the possible ways
in which the four faces of $\Delta$ cut the box $B$,
and then classify the resulting normal fans up to lattice
isomorphism. A computer enumeration gives $1039$ configurations with the
coordinate directions and diagonal planes labelled. Their normal
fans fall into $66$ lattice-isomorphism classes. One would then still need
to determine which of the associated toric manifolds
are diffeomorphic, since distinct fan classes may yield
the same diffeomorphism type.

To prove the classification without listing all $1039$ configurations,
we reduce the problem to fans admitting no smooth point blow-down.
We call these fans \emph{ancestral} and classify them in
Section~\ref{sec:ancestral}.
We prove that their associated toric manifolds represent
exactly $7$ diffeomorphism types.
Every remaining manifold $X_{\Sigma_P}$ is diffeomorphic
to a manifold obtained from one of these $7$ models
by successive point blow-ups.
On the underlying smooth manifolds, each point blow-up
corresponds to connected sum with $\overline{\CP^3}$.

\section{Ancestral fans}\label{sec:ancestral}

\subsection{The polytope family}\label{subsec:polytope-family}

\begin{definition}\label{def:polytope-family}
Let $\mathscr P$ denote the collection of polytopes $P_\alpha$
as the Seifert integral homology sphere
$Y=\Sigma(p_1,\ldots,p_6)$ and the admissible label
$\underline\ell$ vary, subject to $0<\ell_i<p_i$ for
$1\le i\le6$, where $\alpha_i=\pi\ell_i/p_i$.
\end{definition}

For $P=P_\alpha\in\mathscr P$, write
\[
 P=B\cap\Delta,\qquad
 B=\prod_{i=1}^3[a_i,b_i],\qquad 0<a_i<b_i<1,
\]
with $a_i,b_i$ given by \eqref{eq:diagonal-bounds}.
The primitive inward facet normals of $P$ belong to
$\cU=\{u_0,\ldots,u_9\}$, where
\begin{equation}\label{eq:ten-rays}
 \begin{gathered}
 u_0=e_1,\quad u_1=-e_1,\quad
 u_2=e_2,\quad u_3=-e_2,\quad
 u_4=e_3,\quad u_5=-e_3,\\
 u_6=(-1,1,1),\quad u_7=(1,-1,1),\quad
 u_8=(1,1,-1),\quad u_9=(-1,-1,-1).
 \end{gathered}
\end{equation}
Here $e_1,e_2,e_3$ are the standard basis vectors of $N=\Z^3$.
The first six vectors are the inward normals of the facets
of $B$, and the remaining four are those of $\Delta$.
Equivalently,
\begin{equation}\label{eq:supports}
 \begin{gathered}
 P=\{\xi\in N_\R^*:
       \langle\xi,u_j\rangle\ge h_j,\ 0\le j\le9\},\qquad
 (h_0,\ldots,h_9)
 =(a_1,-b_1,a_2,-b_2,a_3,-b_3,0,0,0,-2).
 \end{gathered}
\end{equation}

We call an inequality \emph{active} if its equality set
in $P$ is a facet.
The corresponding facets are called \emph{coordinate facets}
for $0\le j\le5$ and \emph{diagonal facets} for $6\le j\le9$.
Only active inequalities contribute rays to $\Sigma_P$.
For $\xi=(x,y,z)$, put
\[
 \begin{aligned}
 \phi_6(\xi)=x-y-z, \quad
 \phi_7(\xi)=-x+y-z, \quad
 \phi_8(\xi)=-x-y+z, \quad 
 \phi_9(\xi)=x+y+z-2.
 \end{aligned}
\]
We call the four planes $\phi_j=0$, $6\le j\le9$,
the \emph{diagonal planes}.
The plane $\phi_j=0$ removes a vertex $v$ of $B$ when
$\phi_j(v)>0$.

\begin{lemma}\label{lem:family-delzant}
Every polytope in $\mathscr P$ is $3$-dimensional
and Delzant.
\end{lemma}

\begin{proof}
The conclusion follows from
Theorem~\ref{thm:hamiltonian-structure},
Proposition~\ref{prop:moment-polytope}, and
Theorem~\ref{thm:delzant}.
The Delzant condition can also be checked directly.
By Lemma~\ref{lem:cutting-rules}\textup{(i),(iii)}, each vertex
is either a box vertex or the intersection of a diagonal plane
with a box edge. Its three facet normals are therefore either
three signed coordinate vectors or two such vectors in distinct
directions and one diagonal vector. Their determinant is $\pm1$
by \eqref{eq:ten-rays}.
\end{proof}

\begin{lemma}\label{lem:cutting-rules}
Let $P=B\cap\Delta\in\mathscr P$.
The following properties hold.
\begin{enumerate}[label=\textup{(\roman*)}]
\item
No vertex of $B$ lies on a diagonal plane.
\item
Each vertex of $B$ is removed by at most one diagonal plane.
\item
Distinct diagonal planes do not intersect in $B$.
\item
Each edge of $B$ meets at most two diagonal planes.
\item
If a diagonal plane removes exactly two vertices of $B$,
they are the endpoints of an edge in the unique shortest
coordinate direction.
\item
If a diagonal plane removes exactly four non-coplanar
vertices of $B$, no other diagonal plane removes the
remaining four vertices.
\end{enumerate}
\end{lemma}

\begin{proof}

For \textup{(i)}, a box vertex on a diagonal plane would,
by \eqref{eq:diagonal-bounds}, give
$\sum_{i=1}^6\varepsilon_i\ell_i/p_i\in2\Z$
for some $\varepsilon_i\in\{\pm1\}$.
Multiplying by $\prod_i p_i$ and reducing modulo $p_i$,
pairwise coprimality gives $p_i\mid\ell_i$,
contrary to $0<\ell_i<p_i$.
For \textup{(ii)}, the four removed regions inside $(0,1)^3$
are pairwise disjoint, since $\phi_j+\phi_k<0$ there for $j\ne k$.
For \textup{(iii)}, the intersection of any two diagonal
planes lies, within $[0,1]^3$, on its boundary,
whereas $B\subset(0,1)^3$.
For \textup{(iv)}, each diagonal plane meeting an edge
of $B$ removes one of its endpoints.
If more than two diagonal planes met the same edge,
two of them would remove the same endpoint,
contradicting \textup{(ii)}.
For \textup{(v)}, put $\delta_i=b_i-a_i$.
For $6\le j\le9$, let $m_j$ be the unique vertex at which
$\phi_j$ attains its maximum on $B$.
Fix $j$.
For $S\subseteq\{1,2,3\}$, let $v_S$ be obtained from $m_j$
by replacing each coordinate indexed by $S$
with the other endpoint of its interval.
Then
\[
 \phi_j(v_S)=\phi_j(m_j)-\sum_{i\in S}\delta_i.
\]
Thus, if $v_S$ is removed, so is every $v_T$ with $T\subseteq S$.
If exactly two vertices are removed, they must be
$m_j$ and $v_{\{i\}}$ for some $i$, and
\[
 \delta_i<\phi_j(m_j)<\min_{k\ne i}\delta_k.
\]
This proves \textup{(v)}.
For \textup{(vi)}, the four non-coplanar removed vertices
consist of $m_j$ and its three adjacent vertices.
By \textup{(ii)}, a plane removing the remaining four
would therefore attain its maximum at the opposite vertex.
However, no two of $m_6,m_7,m_8,m_9$ are opposite vertices
of $B$, proving \textup{(vi)}.
\end{proof}

\subsection{Ancestral fans and vertex truncations}
\label{subsec:ancestral-definition}

As discussed at the end of Section~\ref{sec:normal-fans},
many normal fan types occur in $\mathscr P$, despite the
restrictions of Lemma~\ref{lem:cutting-rules}.
We first recall two operations on fans and then introduce
ancestral fans as the basic models for our classification.

\begin{definition}\label{def:star-operations}
Let $\Gamma$ be a smooth complete $3$-dimensional fan,
and let $\sigma=\cone(v_1,v_2,v_3)$ be a maximal cone,
where $v_1,v_2,v_3$ are its primitive generators.
Put $w=v_1+v_2+v_3$.
The \emph{star subdivision} of $\Gamma$ at $\sigma$
replaces $\sigma$ by
\begin{equation}\label{eq:three-cones-at-ray}
 \cone(w,v_1,v_2),\qquad
 \cone(w,v_1,v_3),\qquad
 \cone(w,v_2,v_3),
\end{equation}
leaves the other maximal cones unchanged, and includes
all faces of the resulting maximal cones
\cite[Definition~3.3.13]{CLS}.
The resulting fan is again smooth and complete.
The inverse operation removes $\R_{\ge0}w$ and merges
these three cones into $\sigma$, provided they are all the
maximal cones containing that ray. It is called a
\emph{smooth star assembly}
\cite[\S2.1]{DSK}.
\end{definition}

\begin{definition}\label{def:ancestral}
Let $\Gamma$ be the normal fan of a $3$-dimensional
Delzant polytope.
We call $\Gamma$ \emph{ancestral} if it admits no star assembly
as in Definition~\ref{def:star-operations}.
A Delzant polytope is \emph{ancestral} if its normal fan
is ancestral.

Equivalently, for every triangular facet with primitive
inward normal $w$, the primitive inward normals
$v_1,v_2,v_3$ of its three adjacent facets satisfy
$w\ne v_1+v_2+v_3$.
\end{definition}

Indeed, if $w=v_1+v_2+v_3$ in this configuration,
smoothness gives
\[
 |\det(v_1,v_2,v_3)|
 =|\det(w,v_1,v_2)|=1.
\]
Thus $v_1,v_2,v_3$ form a lattice basis, and replacing
the three cones by $\cone(v_1,v_2,v_3)$ and its faces
gives a smooth complete fan.

At the polytope level, a star subdivision is realized
by a sufficiently small vertex truncation whose new
facet has inward normal $w=v_1+v_2+v_3$.
Conversely, a star assembly of $\Sigma_P$ is realized
by deleting the corresponding triangular facet inequality
from the facet presentation of $P$.
This gives a Delzant polytope $\widehat P$, and $P$ is
recovered by truncating its new vertex
\cite[Corollaries~2.20--2.21]{PS}.
Thus $P$ is ancestral precisely when it cannot be obtained
from another Delzant polytope by such a vertex truncation.
On the associated toric varieties, these operations
correspond respectively to a blow-up at a torus fixed
point and the corresponding blow-down
\cite[Proposition~3.3.15]{CLS}.

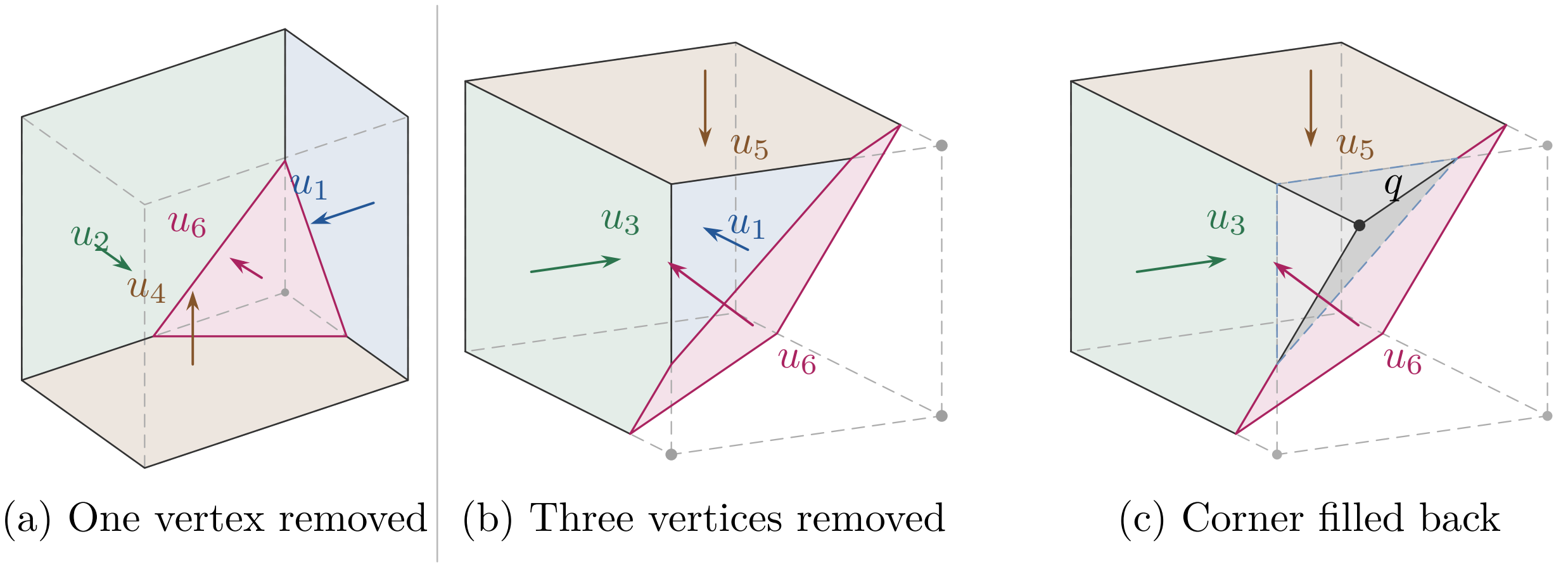
\begin{figure}[htbp]
\centering
\definecolor{normalpink}{RGB}{170,35,96}
\definecolor{normalblue}{RGB}{36,87,151}
\definecolor{normalgreen}{RGB}{44,117,78}
\definecolor{normalbrown}{RGB}{132,85,43}
\resizebox{\linewidth}{!}{%
\begin{tikzpicture}[
 line join=round,line cap=round,
 every node/.style={font=\small},
 box edge/.style={
   gray!65,densely dashed,line width=.35pt
 },
 edge/.style={black!80,line width=.4pt},
 diagonal edge/.style={normalpink,line width=.5pt},
 old facet/.style={normalblue!65,densely dashed,line width=.4pt},
 normal/.style={
   line width=.6pt,
   -{Stealth[length=1.7mm,width=1.1mm]}
 }]

\begin{scope}[
 x={(3cm,1cm)},y={(1.4cm,-1cm)},z={(0cm,3cm)},
 scale=.75]
\coordinate (O) at (0,0,0);
\coordinate (X) at (1,0,0);
\coordinate (Y) at (0,1,0);
\coordinate (XY) at (1,1,0);
\coordinate (Z) at (0,0,1);
\coordinate (XZ) at (1,0,1);
\coordinate (YZ) at (0,1,1);
\coordinate (XYZ) at (1,1,1);
\coordinate (A) at (.5,0,0);
\coordinate (B) at (1,.5,0);
\coordinate (C) at (1,0,.5);

\fill[normalgreen!13]
 (O)--(A)--(C)--(XZ)--(Z)--cycle;
\fill[normalblue!13]
 (B)--(XY)--(XYZ)--(XZ)--(C)--cycle;
\fill[normalbrown!15]
 (O)--(A)--(B)--(XY)--(Y)--cycle;
\fill[normalpink!13]
 (A)--(B)--(C)--cycle;

\draw[box edge]
 (O)--(X)--(XY)--(Y)--cycle
 (Z)--(XZ)--(XYZ)--(YZ)--cycle
 (O)--(Z) (X)--(XZ) (Y)--(YZ) (XY)--(XYZ);
\draw[edge]
 (O)--(A)
 (O)--(Z)--(XZ)--(XYZ)--(XY)--(Y)--(O)
 (XZ)--(C) (XY)--(B);
\draw[diagonal edge] (A)--(B)--(C)--cycle;
\fill[gray!75] (X) circle[radius=1.3pt];

\draw[normal,normalgreen]
 (.28,0,.42)--(.28,.30,.42)
 node[above left=1pt,text=normalgreen] {$u_2$};
\draw[normal,normalblue]
 (1,.72,.58)--(.76,.72,.58)
 node[above=2pt,text=normalblue] {$u_1$};
\draw[normal,normalbrown]
 (.50,.32,0)--(.50,.32,.28)
 node[left=2pt,text=normalbrown] {$u_4$};
\draw[normal,normalpink]
 ({5/6},{1/6},{1/6})
 --({5/6-.23},{1/6+.23},{1/6+.23})
 node[above left=1pt,text=normalpink] {$u_6$};
\end{scope}

\begin{scope}[shift={(6.1cm,.575cm)}]
\begin{scope}[
 x={(1.6cm,-.8cm)},y={(-3.5cm,-.5cm)},z={(0cm,3.5cm)},
 scale=1.1]
\coordinate (O) at (0,0,0);
\coordinate (X) at (1,0,0);
\coordinate (Y) at (0,.6,0);
\coordinate (XY) at (1,.6,0);
\coordinate (Z) at (0,0,.6);
\coordinate (XZ) at (1,0,.6);
\coordinate (YZ) at (0,.6,.6);
\coordinate (XYZ) at (1,.6,.6);
\coordinate (A) at (.2,0,0);
\coordinate (B) at (.8,.6,0);
\coordinate (C) at (1,.6,.2);
\coordinate (D) at (1,.2,.6);
\coordinate (E) at (.8,0,.6);

\fill[normalgreen!13]
 (Y)--(B)--(C)--(XYZ)--(YZ)--cycle;
\fill[normalbrown!15]
 (Z)--(E)--(D)--(XYZ)--(YZ)--cycle;
\fill[normalblue!13]
 (C)--(D)--(XYZ)--cycle;
\fill[normalpink!13]
 (A)--(B)--(C)--(D)--(E)--cycle;

\draw[box edge]
 (O)--(X)--(XY)--(Y)--cycle
 (Z)--(XZ)--(XYZ)--(YZ)--cycle
 (O)--(Z) (X)--(XZ) (Y)--(YZ) (XY)--(XYZ);
\draw[edge]
 (Y)--(B) (Y)--(YZ)--(Z)--(E)
 (YZ)--(XYZ) (C)--(XYZ)--(D);
\draw[diagonal edge]
 (A)--(B)--(C)--(D)--(E)--cycle;
\foreach \v in {X,XY,XZ}
 \fill[gray!75] (\v) circle[radius=1.3pt];

\draw[normal,normalgreen]
 (.32,.6,.25)--(.32,.40,.25)
 node[above=2pt,text=normalgreen] {$u_3$};
\draw[normal,normalbrown]
 (.18,.15,.6)--(.18,.15,.43)
 node[right=2pt,text=normalbrown] {$u_5$};
\draw[normal,normalblue]
 (1,.43,.43)--(.78,.43,.43)
 node[right=2pt,text=normalblue] {$u_1$};
\draw[normal,normalpink]
 (.52,.20,.12)
 node[below right=2pt,text=normalpink] {$u_6$}
 --(.39,.33,.25);
\end{scope}
\end{scope}

\begin{scope}[shift={(11.275cm,.575cm)}]
\begin{scope}[
 x={(1.6cm,-.8cm)},y={(-3.5cm,-.5cm)},z={(0cm,3.5cm)},
 scale=1.1]
\coordinate (O) at (0,0,0);
\coordinate (X) at (1,0,0);
\coordinate (Y) at (0,.6,0);
\coordinate (XY) at (1,.6,0);
\coordinate (Z) at (0,0,.6);
\coordinate (XZ) at (1,0,.6);
\coordinate (YZ) at (0,.6,.6);
\coordinate (XYZ) at (1,.6,.6);
\coordinate (A) at (.2,0,0);
\coordinate (B) at (.8,.6,0);
\coordinate (C) at (1,.6,.2);
\coordinate (D) at (1,.2,.6);
\coordinate (E) at (.8,0,.6);
\coordinate (Q) at (1.4,.6,.6);

\fill[normalgreen!13]
 (Y)--(B)--(C)--(XYZ)--(YZ)--cycle;
\fill[normalbrown!15]
 (Z)--(E)--(D)--(XYZ)--(YZ)--cycle;
\fill[normalpink!13]
 (A)--(B)--(C)--(D)--(E)--cycle;

\fill[gray!16] (C)--(XYZ)--(Q)--cycle;
\fill[gray!25] (D)--(XYZ)--(Q)--cycle;
\fill[gray!36] (C)--(D)--(Q)--cycle;

\draw[box edge]
 (O)--(X)--(XY)--(Y)--cycle
 (Z)--(XZ)--(XYZ)--(YZ)--cycle
 (O)--(Z) (X)--(XZ) (Y)--(YZ) (XY)--(XYZ);

\draw[edge]
 (Y)--(B) (Y)--(YZ)--(Z)--(E)
 (YZ)--(Q) (C)--(Q) (D)--(Q);
\draw[diagonal edge]
 (A)--(B)--(C) (D)--(E)--(A);

\draw[old facet] (C)--(D)--(XYZ)--cycle;
\foreach \v in {X,XY,XZ}
 \fill[gray!65] (\v) circle[radius=1.1pt];
\fill[black!80] (Q) circle[radius=1.3pt];
\node[above right=2pt] at (Q) {$q$};

\draw[normal,normalgreen]
 (.32,.6,.25)--(.32,.40,.25)
 node[above=2pt,text=normalgreen] {$u_3$};
\draw[normal,normalbrown]
 (.18,.15,.6)--(.18,.15,.43)
 node[right=2pt,text=normalbrown] {$u_5$};
\draw[normal,normalpink]
 (.52,.20,.12)
 node[below right=2pt,text=normalpink] {$u_6$}
 --(.39,.33,.25);
\end{scope}
\end{scope}

\draw[gray!55,line width=.4pt] (3.55,-1.55)--(3.55,3.2);
\node at (1.65,-1.2) {(a) One vertex removed};
\node at (5.825,-1.2) {(b) Three vertices removed};
\node at (11,-1.2) {(c) Corner filled back};
\end{tikzpicture}
}
\caption{Schematic illustrations of
Examples~\ref{ex:nonancestral-box} and
\ref{ex:nonancestral-three-vertices}.
The coloured facets and their primitive inward normals
have matching colours.
The triangular facets satisfy $u_6=u_1+u_2+u_4$ in~(a)
and $u_1=u_3+u_5+u_6$ in~(b). (c) shows the corner of~(b) filled back.
The added tetrahedron is grey and extends outside
$B_\alpha$. Thus the fan of (c) is the star-assembly of the fan of (b).}
\label{fig:nonancestral-box}
\label{fig:nonancestral-three-vertices}
\end{figure}

\begin{example}\label{ex:nonancestral-box}
Take $(p_1,\ldots,p_6)=(2,13,5,17,7,19)$ and
$\underline\ell=(1,2,2,2,2,2)$.
The conditions \eqref{eq:labels} and
\eqref{eq:SU2-admissibility} hold, so
$\underline\ell$ is admissible.
By \eqref{eq:diagonal-bounds},
\[
 B_\alpha=
 \left[\frac9{26},\frac{17}{26}\right]
 \times
 \left[\frac{24}{85},\frac{44}{85}\right]
 \times
 \left[\frac{24}{133},\frac{52}{133}\right].
\]
The plane $x=y+z$ removes only the vertex
$(b_1,a_2,a_3)$; the other three diagonal inequalities
are strict throughout $B_\alpha$.
The resulting triangular facet has inward normal $u_6$
and adjacent facet normals $u_1,u_2,u_4$.
Since $u_6=u_1+u_2+u_4$, the polytope $P_\alpha$
is not ancestral.
Filling back this corner recovers $B_\alpha$;
see Figure~\ref{fig:nonancestral-box}(a).
\end{example}

\begin{example}\label{ex:nonancestral-three-vertices}
Take $(p_1,\ldots,p_6)=(5,7,11,13,17,19)$ and
$\underline\ell=(3,2,4,2,6,2)$.
The conditions \eqref{eq:labels} and
\eqref{eq:SU2-admissibility} hold, so
$\underline\ell$ is admissible.
By \eqref{eq:diagonal-bounds},
\[
 B_\alpha=
 \left[\frac{11}{35},\frac{31}{35}\right]
 \times
 \left[\frac{30}{143},\frac{74}{143}\right]
 \times
 \left[\frac{80}{323},\frac{148}{323}\right].
\]
The plane $x=y+z$ removes exactly the vertices
$(b_1,a_2,a_3)$, $(b_1,b_2,a_3)$, and
$(b_1,a_2,b_3)$; the other three diagonal inequalities
are strict throughout $B_\alpha$.
The coordinate facet $x=b_1$ is triangular, with
adjacent facet normals $u_3,u_5,u_6$.
Since $u_1=u_3+u_5+u_6$, the polytope $P_\alpha$
is not ancestral; see
Figure~\ref{fig:nonancestral-three-vertices}(b).

Filling back this corner removes the inequality
$x\le b_1$ and introduces the vertex
$q=(b_2+b_3,b_2,b_3)$.
Since $b_2+b_3>b_1$, the added tetrahedron extends
outside $B_\alpha$, as shown in
Figure~\ref{fig:nonancestral-three-vertices}(c).
\end{example}

\subsection{The thirteen ancestral polytopes}
\label{subsec:thirteen-ancestral}

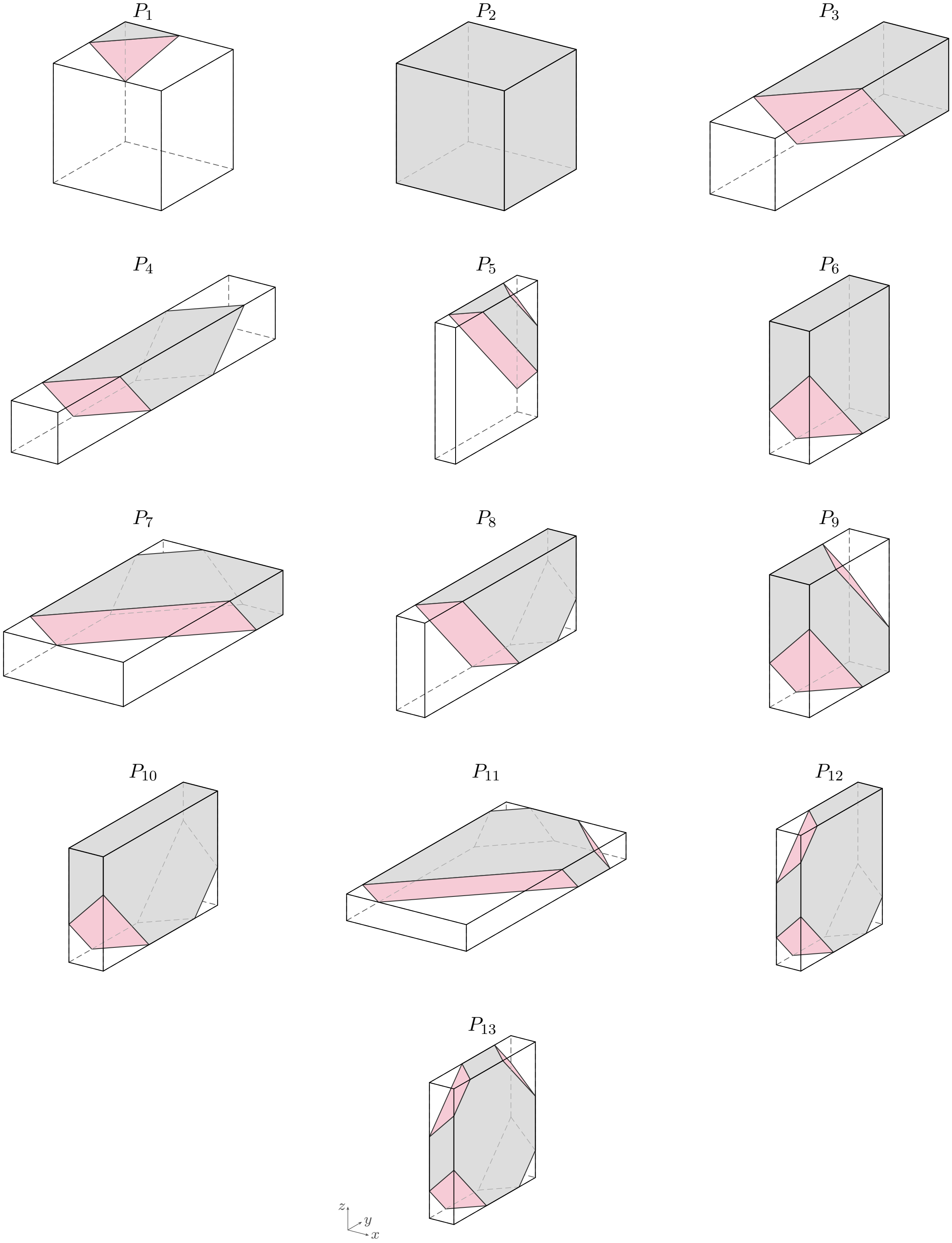
\begin{figure}[p]
\centering
\begin{minipage}[c][.84\textheight][s]{\textwidth}
\centering
{\large\bfseries The thirteen ancestral polytopes}\par\medskip
\begin{minipage}{.32\textwidth}\centering
\resizebox{\linewidth}{!}{%
\begin{tikzpicture}[line join=round,line cap=round]
\useasboundingbox (-3.12,-2.26) rectangle (3.12,2.24);
\draw[black!65,thin,densely dashed] (-1.73826,-1.29085) -- (0.34765,-1.82500);
\draw[black!65,thin,densely dashed] (-1.73826,-1.29085) -- (-0.34765,-0.48963);
\draw[black!65,thin,densely dashed] (-1.73826,-1.29085) -- (-1.73826,1.02378);
\draw[black!65,thin,densely dashed] (-1.73826,1.02378) -- (0.34765,0.48963);
\draw[black!65,thin,densely dashed] (-1.73826,1.02378) -- (-0.34765,1.82500);
\draw[black!65,thin,densely dashed] (-0.34765,-0.48963) -- (1.73826,-1.02378);
\draw[black!65,thin,densely dashed] (-0.34765,-0.48963) -- (-0.34765,1.82500);
\draw[black!65,thin,densely dashed] (-0.34765,1.82500) -- (1.73826,1.29085);
\draw[black!65,thin,densely dashed] (0.34765,-1.82500) -- (1.73826,-1.02378);
\draw[black!65,thin,densely dashed] (0.34765,-1.82500) -- (0.34765,0.48963);
\draw[black!65,thin,densely dashed] (0.34765,0.48963) -- (1.73826,1.29085);
\draw[black!65,thin,densely dashed] (1.73826,-1.02378) -- (1.73826,1.29085);
\filldraw[fill=cutpink,draw=black!80,line width=.48pt] (-1.04295,1.42439) -- (-0.34765,0.66768) -- (0.69530,1.55793) -- cycle;
\filldraw[fill=gray!27,draw=black!80,line width=.48pt] (0.69530,1.55793) -- (-0.34765,1.82500) -- (-1.04295,1.42439) -- cycle;
\draw[black!36,densely dashed,line width=.3pt] (-0.34765,1.82500) -- (-0.34765,0.66768);
\draw[black,line width=.45pt] (-1.73826,-1.29085) -- (0.34765,-1.82500);
\draw[black,line width=.45pt] (-1.73826,-1.29085) -- (-1.73826,1.02378);
\draw[black,line width=.45pt] (-1.73826,1.02378) -- (0.34765,0.48963);
\draw[black,line width=.45pt] (-1.73826,1.02378) -- (-0.34765,1.82500);
\draw[black,line width=.45pt] (-0.34765,1.82500) -- (1.73826,1.29085);
\draw[black,line width=.45pt] (0.34765,-1.82500) -- (1.73826,-1.02378);
\draw[black,line width=.45pt] (0.34765,-1.82500) -- (0.34765,0.48963);
\draw[black,line width=.45pt] (0.34765,0.48963) -- (1.73826,1.29085);
\draw[black,line width=.45pt] (1.73826,-1.02378) -- (1.73826,1.29085);
\node[font=\normalsize] at (0,2.02) {$P_{1}$};
\end{tikzpicture}%
}
\end{minipage}
\hfill
\begin{minipage}{.32\textwidth}\centering
\resizebox{\linewidth}{!}{%
\begin{tikzpicture}[line join=round,line cap=round]
\useasboundingbox (-3.12,-2.26) rectangle (3.12,2.24);
\draw[black!65,thin,densely dashed] (-1.73826,-1.29085) -- (0.34765,-1.82500);
\draw[black!65,thin,densely dashed] (-1.73826,-1.29085) -- (-0.34765,-0.48963);
\draw[black!65,thin,densely dashed] (-1.73826,-1.29085) -- (-1.73826,1.02378);
\draw[black!65,thin,densely dashed] (-1.73826,1.02378) -- (0.34765,0.48963);
\draw[black!65,thin,densely dashed] (-1.73826,1.02378) -- (-0.34765,1.82500);
\draw[black!65,thin,densely dashed] (-0.34765,-0.48963) -- (1.73826,-1.02378);
\draw[black!65,thin,densely dashed] (-0.34765,-0.48963) -- (-0.34765,1.82500);
\draw[black!65,thin,densely dashed] (-0.34765,1.82500) -- (1.73826,1.29085);
\draw[black!65,thin,densely dashed] (0.34765,-1.82500) -- (1.73826,-1.02378);
\draw[black!65,thin,densely dashed] (0.34765,-1.82500) -- (0.34765,0.48963);
\draw[black!65,thin,densely dashed] (0.34765,0.48963) -- (1.73826,1.29085);
\draw[black!65,thin,densely dashed] (1.73826,-1.02378) -- (1.73826,1.29085);
\filldraw[fill=gray!27,draw=black!80,line width=.48pt] (-0.34765,1.82500) -- (-1.73826,1.02378) -- (0.34765,0.48963) -- (1.73826,1.29085) -- cycle;
\filldraw[fill=gray!27,draw=black!80,line width=.48pt] (0.34765,0.48963) -- (0.34765,-1.82500) -- (1.73826,-1.02378) -- (1.73826,1.29085) -- cycle;
\filldraw[fill=gray!27,draw=black!80,line width=.48pt] (-1.73826,1.02378) -- (-1.73826,-1.29085) -- (0.34765,-1.82500) -- (0.34765,0.48963) -- cycle;
\draw[black!36,densely dashed,line width=.3pt] (-1.73826,-1.29085) -- (-0.34765,-0.48963);
\draw[black!36,densely dashed,line width=.3pt] (-0.34765,-0.48963) -- (-0.34765,1.82500);
\draw[black!36,densely dashed,line width=.3pt] (-0.34765,-0.48963) -- (1.73826,-1.02378);
\draw[black,line width=.45pt] (-1.73826,-1.29085) -- (0.34765,-1.82500);
\draw[black,line width=.45pt] (-1.73826,-1.29085) -- (-1.73826,1.02378);
\draw[black,line width=.45pt] (-1.73826,1.02378) -- (0.34765,0.48963);
\draw[black,line width=.45pt] (-1.73826,1.02378) -- (-0.34765,1.82500);
\draw[black,line width=.45pt] (-0.34765,1.82500) -- (1.73826,1.29085);
\draw[black,line width=.45pt] (0.34765,-1.82500) -- (1.73826,-1.02378);
\draw[black,line width=.45pt] (0.34765,-1.82500) -- (0.34765,0.48963);
\draw[black,line width=.45pt] (0.34765,0.48963) -- (1.73826,1.29085);
\draw[black,line width=.45pt] (1.73826,-1.02378) -- (1.73826,1.29085);
\node[font=\normalsize] at (0,2.02) {$P_{2}$};
\end{tikzpicture}%
}
\end{minipage}
\hfill
\begin{minipage}{.32\textwidth}\centering
\resizebox{\linewidth}{!}{%
\begin{tikzpicture}[line join=round,line cap=round]
\useasboundingbox (-3.12,-2.26) rectangle (3.12,2.24);
\draw[black!65,thin,densely dashed] (-2.30575,-1.50294) -- (-1.04807,-1.82500);
\draw[black!65,thin,densely dashed] (-2.30575,-1.50294) -- (1.04807,0.42941);
\draw[black!65,thin,densely dashed] (-2.30575,-1.50294) -- (-2.30575,-0.10735);
\draw[black!65,thin,densely dashed] (-2.30575,-0.10735) -- (-1.04807,-0.42941);
\draw[black!65,thin,densely dashed] (-2.30575,-0.10735) -- (1.04807,1.82500);
\draw[black!65,thin,densely dashed] (1.04807,0.42941) -- (2.30575,0.10735);
\draw[black!65,thin,densely dashed] (1.04807,0.42941) -- (1.04807,1.82500);
\draw[black!65,thin,densely dashed] (1.04807,1.82500) -- (2.30575,1.50294);
\draw[black!65,thin,densely dashed] (-1.04807,-1.82500) -- (2.30575,0.10735);
\draw[black!65,thin,densely dashed] (-1.04807,-1.82500) -- (-1.04807,-0.42941);
\draw[black!65,thin,densely dashed] (-1.04807,-0.42941) -- (2.30575,1.50294);
\draw[black!65,thin,densely dashed] (2.30575,0.10735) -- (2.30575,1.50294);
\filldraw[fill=gray!27,draw=black!80,line width=.48pt] (0.62884,0.53676) -- (1.46729,-0.37574) -- (2.30575,0.10735) -- (2.30575,1.50294) -- cycle;
\filldraw[fill=gray!27,draw=black!80,line width=.48pt] (0.62884,0.53676) -- (2.30575,1.50294) -- (1.04807,1.82500) -- (-1.46729,0.37574) -- cycle;
\filldraw[fill=cutpink,draw=black!80,line width=.48pt] (0.62884,0.53676) -- (-1.46729,0.37574) -- (-0.62884,-0.53676) -- (1.46729,-0.37574) -- cycle;
\draw[black!36,densely dashed,line width=.3pt] (1.04807,0.42941) -- (1.04807,1.82500);
\draw[black!36,densely dashed,line width=.3pt] (1.04807,0.42941) -- (-0.62884,-0.53676);
\draw[black!36,densely dashed,line width=.3pt] (1.04807,0.42941) -- (2.30575,0.10735);
\draw[black,line width=.45pt] (-2.30575,-1.50294) -- (-1.04807,-1.82500);
\draw[black,line width=.45pt] (-2.30575,-1.50294) -- (-2.30575,-0.10735);
\draw[black,line width=.45pt] (-2.30575,-0.10735) -- (-1.04807,-0.42941);
\draw[black,line width=.45pt] (-2.30575,-0.10735) -- (1.04807,1.82500);
\draw[black,line width=.45pt] (1.04807,1.82500) -- (2.30575,1.50294);
\draw[black,line width=.45pt] (-1.04807,-1.82500) -- (2.30575,0.10735);
\draw[black,line width=.45pt] (-1.04807,-1.82500) -- (-1.04807,-0.42941);
\draw[black,line width=.45pt] (-1.04807,-0.42941) -- (2.30575,1.50294);
\draw[black,line width=.45pt] (2.30575,0.10735) -- (2.30575,1.50294);
\node[font=\normalsize] at (0,2.02) {$P_{3}$};
\end{tikzpicture}%
}
\end{minipage}
\par\vfill
\begin{minipage}{.32\textwidth}\centering
\resizebox{\linewidth}{!}{%
\begin{tikzpicture}[line join=round,line cap=round]
\useasboundingbox (-3.12,-2.26) rectangle (3.12,2.24);
\draw[black!65,thin,densely dashed] (-2.55066,-1.59447) -- (-1.65043,-1.82500);
\draw[black!65,thin,densely dashed] (-2.55066,-1.59447) -- (1.65043,0.82605);
\draw[black!65,thin,densely dashed] (-2.55066,-1.59447) -- (-2.55066,-0.59553);
\draw[black!65,thin,densely dashed] (-2.55066,-0.59553) -- (-1.65043,-0.82605);
\draw[black!65,thin,densely dashed] (-2.55066,-0.59553) -- (1.65043,1.82500);
\draw[black!65,thin,densely dashed] (1.65043,0.82605) -- (2.55066,0.59553);
\draw[black!65,thin,densely dashed] (1.65043,0.82605) -- (1.65043,1.82500);
\draw[black!65,thin,densely dashed] (1.65043,1.82500) -- (2.55066,1.59447);
\draw[black!65,thin,densely dashed] (-1.65043,-1.82500) -- (2.55066,0.59553);
\draw[black!65,thin,densely dashed] (-1.65043,-1.82500) -- (-1.65043,-0.82605);
\draw[black!65,thin,densely dashed] (-1.65043,-0.82605) -- (2.55066,1.59447);
\draw[black!65,thin,densely dashed] (2.55066,0.59553) -- (2.55066,1.59447);
\filldraw[fill=gray!27,draw=black!80,line width=.48pt] (-0.45012,-0.13447) -- (0.15004,-0.78763) -- (1.35035,-0.09605) -- (1.95051,1.24868) -- cycle;
\filldraw[fill=gray!27,draw=black!80,line width=.48pt] (0.45012,1.13342) -- (-1.95051,-0.24974) -- (-0.45012,-0.13447) -- (1.95051,1.24868) -- cycle;
\filldraw[fill=cutpink,draw=black!80,line width=.48pt] (-1.95051,-0.24974) -- (-1.35035,-0.90289) -- (0.15004,-0.78763) -- (-0.45012,-0.13447) -- cycle;
\draw[black!36,densely dashed,line width=.3pt] (-1.35035,-0.90289) -- (-0.15004,-0.21132);
\draw[black!36,densely dashed,line width=.3pt] (-0.15004,-0.21132) -- (0.45012,1.13342);
\draw[black!36,densely dashed,line width=.3pt] (-0.15004,-0.21132) -- (1.35035,-0.09605);
\draw[black,line width=.45pt] (-2.55066,-1.59447) -- (-1.65043,-1.82500);
\draw[black,line width=.45pt] (-2.55066,-1.59447) -- (-2.55066,-0.59553);
\draw[black,line width=.45pt] (-2.55066,-0.59553) -- (-1.65043,-0.82605);
\draw[black,line width=.45pt] (-2.55066,-0.59553) -- (1.65043,1.82500);
\draw[black,line width=.45pt] (1.65043,1.82500) -- (2.55066,1.59447);
\draw[black,line width=.45pt] (-1.65043,-1.82500) -- (2.55066,0.59553);
\draw[black,line width=.45pt] (-1.65043,-1.82500) -- (-1.65043,-0.82605);
\draw[black,line width=.45pt] (-1.65043,-0.82605) -- (2.55066,1.59447);
\draw[black,line width=.45pt] (2.55066,0.59553) -- (2.55066,1.59447);
\node[font=\normalsize] at (0,2.02) {$P_{4}$};
\end{tikzpicture}%
}
\end{minipage}
\hfill
\begin{minipage}{.32\textwidth}\centering
\resizebox{\linewidth}{!}{%
\begin{tikzpicture}[line join=round,line cap=round]
\useasboundingbox (-3.12,-2.26) rectangle (3.12,2.24);
\draw[black!65,thin,densely dashed] (-0.98984,-1.72361) -- (-0.59390,-1.82500);
\draw[black!65,thin,densely dashed] (-0.98984,-1.72361) -- (0.59390,-0.81111);
\draw[black!65,thin,densely dashed] (-0.98984,-1.72361) -- (-0.98984,0.91250);
\draw[black!65,thin,densely dashed] (-0.98984,0.91250) -- (-0.59390,0.81111);
\draw[black!65,thin,densely dashed] (-0.98984,0.91250) -- (0.59390,1.82500);
\draw[black!65,thin,densely dashed] (0.59390,-0.81111) -- (0.98984,-0.91250);
\draw[black!65,thin,densely dashed] (0.59390,-0.81111) -- (0.59390,1.82500);
\draw[black!65,thin,densely dashed] (0.59390,1.82500) -- (0.98984,1.72361);
\draw[black!65,thin,densely dashed] (-0.59390,-1.82500) -- (0.98984,-0.91250);
\draw[black!65,thin,densely dashed] (-0.59390,-1.82500) -- (-0.59390,0.81111);
\draw[black!65,thin,densely dashed] (-0.59390,0.81111) -- (0.98984,1.72361);
\draw[black!65,thin,densely dashed] (0.98984,-0.91250) -- (0.98984,1.72361);
\filldraw[fill=cutpink,draw=black!80,line width=.48pt] (0.98984,0.84491) -- (0.59390,1.38565) -- (0.32995,1.67292) -- (0.46193,1.41944) -- cycle;
\filldraw[fill=gray!27,draw=black!80,line width=.48pt] (-0.06599,1.11528) -- (0.98984,-0.03380) -- (0.98984,0.84491) -- (0.46193,1.41944) -- cycle;
\filldraw[fill=cutpink,draw=black!80,line width=.48pt] (-0.72588,1.06458) -- (0.59390,-0.37176) -- (0.98984,-0.03380) -- (-0.06599,1.11528) -- cycle;
\filldraw[fill=gray!27,draw=black!80,line width=.48pt] (0.32995,1.67292) -- (-0.72588,1.06458) -- (-0.06599,1.11528) -- (0.46193,1.41944) -- cycle;
\draw[black!36,densely dashed,line width=.3pt] (0.59390,-0.37176) -- (0.59390,1.38565);
\draw[black,line width=.45pt] (-0.98984,-1.72361) -- (-0.59390,-1.82500);
\draw[black,line width=.45pt] (-0.98984,-1.72361) -- (-0.98984,0.91250);
\draw[black,line width=.45pt] (-0.98984,0.91250) -- (-0.59390,0.81111);
\draw[black,line width=.45pt] (-0.98984,0.91250) -- (0.59390,1.82500);
\draw[black,line width=.45pt] (0.59390,1.82500) -- (0.98984,1.72361);
\draw[black,line width=.45pt] (-0.59390,-1.82500) -- (0.98984,-0.91250);
\draw[black,line width=.45pt] (-0.59390,-1.82500) -- (-0.59390,0.81111);
\draw[black,line width=.45pt] (-0.59390,0.81111) -- (0.98984,1.72361);
\draw[black,line width=.45pt] (0.98984,-0.91250) -- (0.98984,1.72361);
\node[font=\normalsize] at (0,2.02) {$P_{5}$};
\end{tikzpicture}%
}
\end{minipage}
\hfill
\begin{minipage}{.32\textwidth}\centering
\resizebox{\linewidth}{!}{%
\begin{tikzpicture}[line join=round,line cap=round]
\useasboundingbox (-3.12,-2.26) rectangle (3.12,2.24);
\draw[black!65,thin,densely dashed] (-1.15571,-1.62770) -- (-0.38524,-1.82500);
\draw[black!65,thin,densely dashed] (-1.15571,-1.62770) -- (0.38524,-0.73986);
\draw[black!65,thin,densely dashed] (-1.15571,-1.62770) -- (-1.15571,0.93716);
\draw[black!65,thin,densely dashed] (-1.15571,0.93716) -- (-0.38524,0.73986);
\draw[black!65,thin,densely dashed] (-1.15571,0.93716) -- (0.38524,1.82500);
\draw[black!65,thin,densely dashed] (0.38524,-0.73986) -- (1.15571,-0.93716);
\draw[black!65,thin,densely dashed] (0.38524,-0.73986) -- (0.38524,1.82500);
\draw[black!65,thin,densely dashed] (0.38524,1.82500) -- (1.15571,1.62770);
\draw[black!65,thin,densely dashed] (-0.38524,-1.82500) -- (1.15571,-0.93716);
\draw[black!65,thin,densely dashed] (-0.38524,-1.82500) -- (-0.38524,0.73986);
\draw[black!65,thin,densely dashed] (-0.38524,0.73986) -- (1.15571,1.62770);
\draw[black!65,thin,densely dashed] (1.15571,-0.93716) -- (1.15571,1.62770);
\filldraw[fill=gray!27,draw=black!80,line width=.48pt] (1.15571,1.62770) -- (-0.38524,0.73986) -- (-0.38524,-0.11509) -- (0.64206,-1.23311) -- (1.15571,-0.93716) -- cycle;
\filldraw[fill=cutpink,draw=black!80,line width=.48pt] (-0.38524,-0.11509) -- (-1.15571,-0.77275) -- (-0.64206,-1.33176) -- (0.64206,-1.23311) -- cycle;
\filldraw[fill=gray!27,draw=black!80,line width=.48pt] (0.38524,1.82500) -- (-1.15571,0.93716) -- (-0.38524,0.73986) -- (1.15571,1.62770) -- cycle;
\filldraw[fill=gray!27,draw=black!80,line width=.48pt] (-0.38524,-0.11509) -- (-0.38524,0.73986) -- (-1.15571,0.93716) -- (-1.15571,-0.77275) -- cycle;
\draw[black!36,densely dashed,line width=.3pt] (0.38524,-0.73986) -- (0.38524,1.82500);
\draw[black!36,densely dashed,line width=.3pt] (0.38524,-0.73986) -- (-0.64206,-1.33176);
\draw[black!36,densely dashed,line width=.3pt] (0.38524,-0.73986) -- (1.15571,-0.93716);
\draw[black,line width=.45pt] (-1.15571,-1.62770) -- (-0.38524,-1.82500);
\draw[black,line width=.45pt] (-1.15571,-1.62770) -- (-1.15571,0.93716);
\draw[black,line width=.45pt] (-1.15571,0.93716) -- (-0.38524,0.73986);
\draw[black,line width=.45pt] (-1.15571,0.93716) -- (0.38524,1.82500);
\draw[black,line width=.45pt] (0.38524,1.82500) -- (1.15571,1.62770);
\draw[black,line width=.45pt] (-0.38524,-1.82500) -- (1.15571,-0.93716);
\draw[black,line width=.45pt] (-0.38524,-1.82500) -- (-0.38524,0.73986);
\draw[black,line width=.45pt] (-0.38524,0.73986) -- (1.15571,1.62770);
\draw[black,line width=.45pt] (1.15571,-0.93716) -- (1.15571,1.62770);
\node[font=\normalsize] at (0,2.02) {$P_{6}$};
\end{tikzpicture}%
}
\end{minipage}
\par\vfill
\begin{minipage}{.32\textwidth}\centering
\resizebox{\linewidth}{!}{%
\begin{tikzpicture}[line join=round,line cap=round]
\useasboundingbox (-3.12,-2.26) rectangle (3.12,2.24);
\draw[black!65,thin,densely dashed] (-2.70000,-1.02064) -- (-0.38571,-1.61326);
\draw[black!65,thin,densely dashed] (-2.70000,-1.02064) -- (0.38571,0.75725);
\draw[black!65,thin,densely dashed] (-2.70000,-1.02064) -- (-2.70000,-0.16462);
\draw[black!65,thin,densely dashed] (-2.70000,-0.16462) -- (-0.38571,-0.75725);
\draw[black!65,thin,densely dashed] (-2.70000,-0.16462) -- (0.38571,1.61326);
\draw[black!65,thin,densely dashed] (0.38571,0.75725) -- (2.70000,0.16462);
\draw[black!65,thin,densely dashed] (0.38571,0.75725) -- (0.38571,1.61326);
\draw[black!65,thin,densely dashed] (0.38571,1.61326) -- (2.70000,1.02064);
\draw[black!65,thin,densely dashed] (-0.38571,-1.61326) -- (2.70000,0.16462);
\draw[black!65,thin,densely dashed] (-0.38571,-1.61326) -- (-0.38571,-0.75725);
\draw[black!65,thin,densely dashed] (-0.38571,-0.75725) -- (2.70000,1.02064);
\draw[black!65,thin,densely dashed] (2.70000,0.16462) -- (2.70000,1.02064);
\filldraw[fill=gray!27,draw=black!80,line width=.48pt] (1.67143,0.42801) -- (2.18571,-0.13170) -- (2.70000,0.16462) -- (2.70000,1.02064) -- cycle;
\filldraw[fill=gray!27,draw=black!80,line width=.48pt] (1.15714,1.41572) -- (-0.12857,1.31695) -- (-2.18571,0.13170) -- (1.67143,0.42801) -- (2.70000,1.02064) -- cycle;
\filldraw[fill=cutpink,draw=black!80,line width=.48pt] (-2.18571,0.13170) -- (-1.67143,-0.42801) -- (2.18571,-0.13170) -- (1.67143,0.42801) -- cycle;
\draw[black!36,densely dashed,line width=.3pt] (-1.67143,-0.42801) -- (-0.64286,0.16462);
\draw[black!36,densely dashed,line width=.3pt] (-0.64286,0.16462) -- (-0.12857,1.31695);
\draw[black!36,densely dashed,line width=.3pt] (-0.64286,0.16462) -- (1.92857,0.36216);
\draw[black!36,densely dashed,line width=.3pt] (2.70000,0.16462) -- (1.92857,0.36216);
\draw[black!36,densely dashed,line width=.3pt] (1.92857,0.36216) -- (1.15714,1.41572);
\draw[black,line width=.45pt] (-2.70000,-1.02064) -- (-0.38571,-1.61326);
\draw[black,line width=.45pt] (-2.70000,-1.02064) -- (-2.70000,-0.16462);
\draw[black,line width=.45pt] (-2.70000,-0.16462) -- (-0.38571,-0.75725);
\draw[black,line width=.45pt] (-2.70000,-0.16462) -- (0.38571,1.61326);
\draw[black,line width=.45pt] (0.38571,1.61326) -- (2.70000,1.02064);
\draw[black,line width=.45pt] (-0.38571,-1.61326) -- (2.70000,0.16462);
\draw[black,line width=.45pt] (-0.38571,-1.61326) -- (-0.38571,-0.75725);
\draw[black,line width=.45pt] (-0.38571,-0.75725) -- (2.70000,1.02064);
\draw[black,line width=.45pt] (2.70000,0.16462) -- (2.70000,1.02064);
\node[font=\normalsize] at (0,2.02) {$P_{7}$};
\end{tikzpicture}%
}
\end{minipage}
\hfill
\begin{minipage}{.32\textwidth}\centering
\resizebox{\linewidth}{!}{%
\begin{tikzpicture}[line join=round,line cap=round]
\useasboundingbox (-3.12,-2.26) rectangle (3.12,2.24);
\draw[black!65,thin,densely dashed] (-1.73603,-1.68462) -- (-1.18781,-1.82500);
\draw[black!65,thin,densely dashed] (-1.73603,-1.68462) -- (1.18781,0.00000);
\draw[black!65,thin,densely dashed] (-1.73603,-1.68462) -- (-1.73603,0.14038);
\draw[black!65,thin,densely dashed] (-1.73603,0.14038) -- (-1.18781,0.00000);
\draw[black!65,thin,densely dashed] (-1.73603,0.14038) -- (1.18781,1.82500);
\draw[black!65,thin,densely dashed] (1.18781,0.00000) -- (1.73603,-0.14038);
\draw[black!65,thin,densely dashed] (1.18781,0.00000) -- (1.18781,1.82500);
\draw[black!65,thin,densely dashed] (1.18781,1.82500) -- (1.73603,1.68462);
\draw[black!65,thin,densely dashed] (-1.18781,-1.82500) -- (1.73603,-0.14038);
\draw[black!65,thin,densely dashed] (-1.18781,-1.82500) -- (-1.18781,0.00000);
\draw[black!65,thin,densely dashed] (-1.18781,0.00000) -- (1.73603,1.68462);
\draw[black!65,thin,densely dashed] (1.73603,-0.14038) -- (1.73603,1.68462);
\filldraw[fill=gray!27,draw=black!80,line width=.48pt] (0.63959,-0.77212) -- (1.37055,-0.35096) -- (1.73603,0.46795) -- (1.73603,1.68462) -- (-0.45685,0.42115) -- cycle;
\filldraw[fill=gray!27,draw=black!80,line width=.48pt] (-0.45685,0.42115) -- (1.73603,1.68462) -- (1.18781,1.82500) -- (-1.37055,0.35096) -- cycle;
\filldraw[fill=cutpink,draw=black!80,line width=.48pt] (-0.45685,0.42115) -- (-1.37055,0.35096) -- (-0.27411,-0.84231) -- (0.63959,-0.77212) -- cycle;
\draw[black!36,densely dashed,line width=.3pt] (1.18781,1.82500) -- (1.18781,1.21667);
\draw[black!36,densely dashed,line width=.3pt] (1.18781,1.21667) -- (0.45685,-0.42115);
\draw[black!36,densely dashed,line width=.3pt] (1.18781,1.21667) -- (1.73603,0.46795);
\draw[black!36,densely dashed,line width=.3pt] (-0.27411,-0.84231) -- (0.45685,-0.42115);
\draw[black!36,densely dashed,line width=.3pt] (0.45685,-0.42115) -- (1.37055,-0.35096);
\draw[black,line width=.45pt] (-1.73603,-1.68462) -- (-1.18781,-1.82500);
\draw[black,line width=.45pt] (-1.73603,-1.68462) -- (-1.73603,0.14038);
\draw[black,line width=.45pt] (-1.73603,0.14038) -- (-1.18781,0.00000);
\draw[black,line width=.45pt] (-1.73603,0.14038) -- (1.18781,1.82500);
\draw[black,line width=.45pt] (1.18781,1.82500) -- (1.73603,1.68462);
\draw[black,line width=.45pt] (-1.18781,-1.82500) -- (1.73603,-0.14038);
\draw[black,line width=.45pt] (-1.18781,-1.82500) -- (-1.18781,0.00000);
\draw[black,line width=.45pt] (-1.18781,0.00000) -- (1.73603,1.68462);
\draw[black,line width=.45pt] (1.73603,-0.14038) -- (1.73603,1.68462);
\node[font=\normalsize] at (0,2.02) {$P_{8}$};
\end{tikzpicture}%
}
\end{minipage}
\hfill
\begin{minipage}{.32\textwidth}\centering
\resizebox{\linewidth}{!}{%
\begin{tikzpicture}[line join=round,line cap=round]
\useasboundingbox (-3.12,-2.26) rectangle (3.12,2.24);
\draw[black!65,thin,densely dashed] (-1.15571,-1.62770) -- (-0.38524,-1.82500);
\draw[black!65,thin,densely dashed] (-1.15571,-1.62770) -- (0.38524,-0.73986);
\draw[black!65,thin,densely dashed] (-1.15571,-1.62770) -- (-1.15571,0.93716);
\draw[black!65,thin,densely dashed] (-1.15571,0.93716) -- (-0.38524,0.73986);
\draw[black!65,thin,densely dashed] (-1.15571,0.93716) -- (0.38524,1.82500);
\draw[black!65,thin,densely dashed] (0.38524,-0.73986) -- (1.15571,-0.93716);
\draw[black!65,thin,densely dashed] (0.38524,-0.73986) -- (0.38524,1.82500);
\draw[black!65,thin,densely dashed] (0.38524,1.82500) -- (1.15571,1.62770);
\draw[black!65,thin,densely dashed] (-0.38524,-1.82500) -- (1.15571,-0.93716);
\draw[black!65,thin,densely dashed] (-0.38524,-1.82500) -- (-0.38524,0.73986);
\draw[black!65,thin,densely dashed] (-0.38524,0.73986) -- (1.15571,1.62770);
\draw[black!65,thin,densely dashed] (1.15571,-0.93716) -- (1.15571,1.62770);
\filldraw[fill=cutpink,draw=black!80,line width=.48pt] (1.15571,-0.08221) -- (0.38524,0.97005) -- (-0.12841,1.52905) -- (0.12841,1.03581) -- cycle;
\filldraw[fill=gray!27,draw=black!80,line width=.48pt] (1.15571,-0.08221) -- (0.12841,1.03581) -- (-0.38524,0.73986) -- (-0.38524,-0.11509) -- (0.64206,-1.23311) -- (1.15571,-0.93716) -- cycle;
\filldraw[fill=cutpink,draw=black!80,line width=.48pt] (-0.38524,-0.11509) -- (-1.15571,-0.77275) -- (-0.64206,-1.33176) -- (0.64206,-1.23311) -- cycle;
\filldraw[fill=gray!27,draw=black!80,line width=.48pt] (-0.12841,1.52905) -- (-1.15571,0.93716) -- (-0.38524,0.73986) -- (0.12841,1.03581) -- cycle;
\filldraw[fill=gray!27,draw=black!80,line width=.48pt] (-0.38524,-0.11509) -- (-0.38524,0.73986) -- (-1.15571,0.93716) -- (-1.15571,-0.77275) -- cycle;
\draw[black!36,densely dashed,line width=.3pt] (0.38524,-0.73986) -- (0.38524,0.97005);
\draw[black!36,densely dashed,line width=.3pt] (0.38524,-0.73986) -- (-0.64206,-1.33176);
\draw[black!36,densely dashed,line width=.3pt] (0.38524,-0.73986) -- (1.15571,-0.93716);
\draw[black,line width=.45pt] (-1.15571,-1.62770) -- (-0.38524,-1.82500);
\draw[black,line width=.45pt] (-1.15571,-1.62770) -- (-1.15571,0.93716);
\draw[black,line width=.45pt] (-1.15571,0.93716) -- (-0.38524,0.73986);
\draw[black,line width=.45pt] (-1.15571,0.93716) -- (0.38524,1.82500);
\draw[black,line width=.45pt] (0.38524,1.82500) -- (1.15571,1.62770);
\draw[black,line width=.45pt] (-0.38524,-1.82500) -- (1.15571,-0.93716);
\draw[black,line width=.45pt] (-0.38524,-1.82500) -- (-0.38524,0.73986);
\draw[black,line width=.45pt] (-0.38524,0.73986) -- (1.15571,1.62770);
\draw[black,line width=.45pt] (1.15571,-0.93716) -- (1.15571,1.62770);
\node[font=\normalsize] at (0,2.02) {$P_{9}$};
\end{tikzpicture}%
}
\end{minipage}
\par\vfill
\begin{minipage}{.32\textwidth}\centering
\resizebox{\linewidth}{!}{%
\begin{tikzpicture}[line join=round,line cap=round]
\useasboundingbox (-3.12,-2.26) rectangle (3.12,2.24);
\draw[black!65,thin,densely dashed] (-1.43642,-1.65523) -- (-0.77346,-1.82500);
\draw[black!65,thin,densely dashed] (-1.43642,-1.65523) -- (0.77346,-0.38198);
\draw[black!65,thin,densely dashed] (-1.43642,-1.65523) -- (-1.43642,0.55174);
\draw[black!65,thin,densely dashed] (-1.43642,0.55174) -- (-0.77346,0.38198);
\draw[black!65,thin,densely dashed] (-1.43642,0.55174) -- (0.77346,1.82500);
\draw[black!65,thin,densely dashed] (0.77346,-0.38198) -- (1.43642,-0.55174);
\draw[black!65,thin,densely dashed] (0.77346,-0.38198) -- (0.77346,1.82500);
\draw[black!65,thin,densely dashed] (0.77346,1.82500) -- (1.43642,1.65523);
\draw[black!65,thin,densely dashed] (-0.77346,-1.82500) -- (1.43642,-0.55174);
\draw[black!65,thin,densely dashed] (-0.77346,-1.82500) -- (-0.77346,0.38198);
\draw[black!65,thin,densely dashed] (-0.77346,0.38198) -- (1.43642,1.65523);
\draw[black!65,thin,densely dashed] (1.43642,-0.55174) -- (1.43642,1.65523);
\filldraw[fill=gray!27,draw=black!80,line width=.48pt] (1.43642,0.18391) -- (1.43642,1.65523) -- (-0.77346,0.38198) -- (-0.77346,-0.35368) -- (0.11049,-1.31570) -- (0.99444,-0.80640) -- cycle;
\filldraw[fill=gray!27,draw=black!80,line width=.48pt] (0.77346,1.82500) -- (-1.43642,0.55174) -- (-0.77346,0.38198) -- (1.43642,1.65523) -- cycle;
\filldraw[fill=cutpink,draw=black!80,line width=.48pt] (-0.77346,-0.35368) -- (-1.43642,-0.91957) -- (-0.99444,-1.40058) -- (0.11049,-1.31570) -- cycle;
\filldraw[fill=gray!27,draw=black!80,line width=.48pt] (-0.77346,-0.35368) -- (-0.77346,0.38198) -- (-1.43642,0.55174) -- (-1.43642,-0.91957) -- cycle;
\draw[black!36,densely dashed,line width=.3pt] (0.77346,1.82500) -- (0.77346,1.08934);
\draw[black!36,densely dashed,line width=.3pt] (0.77346,1.08934) -- (-0.11049,-0.89128);
\draw[black!36,densely dashed,line width=.3pt] (0.77346,1.08934) -- (1.43642,0.18391);
\draw[black!36,densely dashed,line width=.3pt] (-0.99444,-1.40058) -- (-0.11049,-0.89128);
\draw[black!36,densely dashed,line width=.3pt] (-0.11049,-0.89128) -- (0.99444,-0.80640);
\draw[black,line width=.45pt] (-1.43642,-1.65523) -- (-0.77346,-1.82500);
\draw[black,line width=.45pt] (-1.43642,-1.65523) -- (-1.43642,0.55174);
\draw[black,line width=.45pt] (-1.43642,0.55174) -- (-0.77346,0.38198);
\draw[black,line width=.45pt] (-1.43642,0.55174) -- (0.77346,1.82500);
\draw[black,line width=.45pt] (0.77346,1.82500) -- (1.43642,1.65523);
\draw[black,line width=.45pt] (-0.77346,-1.82500) -- (1.43642,-0.55174);
\draw[black,line width=.45pt] (-0.77346,-1.82500) -- (-0.77346,0.38198);
\draw[black,line width=.45pt] (-0.77346,0.38198) -- (1.43642,1.65523);
\draw[black,line width=.45pt] (1.43642,-0.55174) -- (1.43642,1.65523);
\node[font=\normalsize] at (0,2.02) {$P_{10}$};
\end{tikzpicture}%
}
\end{minipage}
\hfill
\begin{minipage}{.32\textwidth}\centering
\resizebox{\linewidth}{!}{%
\begin{tikzpicture}[line join=round,line cap=round]
\useasboundingbox (-3.12,-2.26) rectangle (3.12,2.24);
\draw[black!65,thin,densely dashed] (-2.70000,-0.84943) -- (-0.38571,-1.44206);
\draw[black!65,thin,densely dashed] (-2.70000,-0.84943) -- (0.38571,0.92845);
\draw[black!65,thin,densely dashed] (-2.70000,-0.84943) -- (-2.70000,-0.33582);
\draw[black!65,thin,densely dashed] (-2.70000,-0.33582) -- (-0.38571,-0.92845);
\draw[black!65,thin,densely dashed] (-2.70000,-0.33582) -- (0.38571,1.44206);
\draw[black!65,thin,densely dashed] (0.38571,0.92845) -- (2.70000,0.33582);
\draw[black!65,thin,densely dashed] (0.38571,0.92845) -- (0.38571,1.44206);
\draw[black!65,thin,densely dashed] (0.38571,1.44206) -- (2.70000,0.84943);
\draw[black!65,thin,densely dashed] (-0.38571,-1.44206) -- (2.70000,0.33582);
\draw[black!65,thin,densely dashed] (-0.38571,-1.44206) -- (-0.38571,-0.92845);
\draw[black!65,thin,densely dashed] (-0.38571,-0.92845) -- (2.70000,0.84943);
\draw[black!65,thin,densely dashed] (2.70000,0.33582) -- (2.70000,0.84943);
\filldraw[fill=cutpink,draw=black!80,line width=.48pt] (2.08286,0.49386) -- (2.39143,0.15803) -- (2.23714,0.45435) -- (1.77429,1.08648) -- cycle;
\filldraw[fill=gray!27,draw=black!80,line width=.48pt] (1.77429,1.08648) -- (0.84857,1.32354) -- (0.07714,1.26427) -- (-2.39143,-0.15803) -- (1.46571,0.13828) -- (2.08286,0.49386) -- cycle;
\filldraw[fill=gray!27,draw=black!80,line width=.48pt] (2.08286,0.49386) -- (1.46571,0.13828) -- (1.77429,-0.19754) -- (2.39143,0.15803) -- cycle;
\filldraw[fill=cutpink,draw=black!80,line width=.48pt] (1.46571,0.13828) -- (-2.39143,-0.15803) -- (-2.08286,-0.49386) -- (1.77429,-0.19754) -- cycle;
\draw[black!36,densely dashed,line width=.3pt] (-2.08286,-0.49386) -- (-0.23143,0.57287);
\draw[black!36,densely dashed,line width=.3pt] (-0.23143,0.57287) -- (0.07714,1.26427);
\draw[black!36,densely dashed,line width=.3pt] (-0.23143,0.57287) -- (1.31143,0.69140);
\draw[black!36,densely dashed,line width=.3pt] (1.31143,0.69140) -- (2.23714,0.45435);
\draw[black!36,densely dashed,line width=.3pt] (1.31143,0.69140) -- (0.84857,1.32354);
\draw[black,line width=.45pt] (-2.70000,-0.84943) -- (-0.38571,-1.44206);
\draw[black,line width=.45pt] (-2.70000,-0.84943) -- (-2.70000,-0.33582);
\draw[black,line width=.45pt] (-2.70000,-0.33582) -- (-0.38571,-0.92845);
\draw[black,line width=.45pt] (-2.70000,-0.33582) -- (0.38571,1.44206);
\draw[black,line width=.45pt] (0.38571,1.44206) -- (2.70000,0.84943);
\draw[black,line width=.45pt] (-0.38571,-1.44206) -- (2.70000,0.33582);
\draw[black,line width=.45pt] (-0.38571,-1.44206) -- (-0.38571,-0.92845);
\draw[black,line width=.45pt] (-0.38571,-0.92845) -- (2.70000,0.84943);
\draw[black,line width=.45pt] (2.70000,0.33582) -- (2.70000,0.84943);
\node[font=\normalsize] at (0,2.02) {$P_{11}$};
\end{tikzpicture}%
}
\end{minipage}
\hfill
\begin{minipage}{.32\textwidth}\centering
\resizebox{\linewidth}{!}{%
\begin{tikzpicture}[line join=round,line cap=round]
\useasboundingbox (-3.12,-2.26) rectangle (3.12,2.24);
\draw[black!65,thin,densely dashed] (-1.02375,-1.70401) -- (-0.55125,-1.82500);
\draw[black!65,thin,densely dashed] (-1.02375,-1.70401) -- (0.55125,-0.79655);
\draw[black!65,thin,densely dashed] (-1.02375,-1.70401) -- (-1.02375,0.91754);
\draw[black!65,thin,densely dashed] (-1.02375,0.91754) -- (-0.55125,0.79655);
\draw[black!65,thin,densely dashed] (-1.02375,0.91754) -- (0.55125,1.82500);
\draw[black!65,thin,densely dashed] (0.55125,-0.79655) -- (1.02375,-0.91754);
\draw[black!65,thin,densely dashed] (0.55125,-0.79655) -- (0.55125,1.82500);
\draw[black!65,thin,densely dashed] (0.55125,1.82500) -- (1.02375,1.70401);
\draw[black!65,thin,densely dashed] (-0.55125,-1.82500) -- (1.02375,-0.91754);
\draw[black!65,thin,densely dashed] (-0.55125,-1.82500) -- (-0.55125,0.79655);
\draw[black!65,thin,densely dashed] (-0.55125,0.79655) -- (1.02375,1.70401);
\draw[black!65,thin,densely dashed] (1.02375,-0.91754) -- (1.02375,1.70401);
\filldraw[fill=gray!27,draw=black!80,line width=.48pt] (1.02375,1.70401) -- (-0.23625,0.97804) -- (-0.55125,0.27224) -- (-0.55125,-0.77638) -- (0.07875,-1.46202) -- (0.70875,-1.09903) -- (1.02375,-0.39323) -- cycle;
\filldraw[fill=gray!27,draw=black!80,line width=.48pt] (1.02375,1.70401) -- (0.55125,1.82500) -- (-0.39375,1.28052) -- (-0.23625,0.97804) -- cycle;
\filldraw[fill=cutpink,draw=black!80,line width=.48pt] (-0.55125,-0.77638) -- (-1.02375,-1.17970) -- (-0.70875,-1.52251) -- (0.07875,-1.46202) -- cycle;
\filldraw[fill=gray!27,draw=black!80,line width=.48pt] (-1.02375,-0.13108) -- (-1.02375,-1.17970) -- (-0.55125,-0.77638) -- (-0.55125,0.27224) -- cycle;
\filldraw[fill=cutpink,draw=black!80,line width=.48pt] (-0.39375,1.28052) -- (-1.02375,-0.13108) -- (-0.55125,0.27224) -- (-0.23625,0.97804) -- cycle;
\draw[black!36,densely dashed,line width=.3pt] (0.55125,1.82500) -- (0.55125,0.25207);
\draw[black!36,densely dashed,line width=.3pt] (0.55125,0.25207) -- (-0.07875,-1.15953);
\draw[black!36,densely dashed,line width=.3pt] (0.55125,0.25207) -- (1.02375,-0.39323);
\draw[black!36,densely dashed,line width=.3pt] (-0.70875,-1.52251) -- (-0.07875,-1.15953);
\draw[black!36,densely dashed,line width=.3pt] (-0.07875,-1.15953) -- (0.70875,-1.09903);
\draw[black,line width=.45pt] (-1.02375,-1.70401) -- (-0.55125,-1.82500);
\draw[black,line width=.45pt] (-1.02375,-1.70401) -- (-1.02375,0.91754);
\draw[black,line width=.45pt] (-1.02375,0.91754) -- (-0.55125,0.79655);
\draw[black,line width=.45pt] (-1.02375,0.91754) -- (0.55125,1.82500);
\draw[black,line width=.45pt] (0.55125,1.82500) -- (1.02375,1.70401);
\draw[black,line width=.45pt] (-0.55125,-1.82500) -- (1.02375,-0.91754);
\draw[black,line width=.45pt] (-0.55125,-1.82500) -- (-0.55125,0.79655);
\draw[black,line width=.45pt] (-0.55125,0.79655) -- (1.02375,1.70401);
\draw[black,line width=.45pt] (1.02375,-0.91754) -- (1.02375,1.70401);
\node[font=\normalsize] at (0,2.02) {$P_{12}$};
\end{tikzpicture}%
}
\end{minipage}
\par\vfill
\hfill
\begin{minipage}{.32\textwidth}\centering
\resizebox{\linewidth}{!}{%
\begin{tikzpicture}[line join=round,line cap=round]
\useasboundingbox (-3.12,-2.26) rectangle (3.12,2.24);
\draw[black!65,thin,densely dashed] (-1.02375,-1.70401) -- (-0.55125,-1.82500);
\draw[black!65,thin,densely dashed] (-1.02375,-1.70401) -- (0.55125,-0.79655);
\draw[black!65,thin,densely dashed] (-1.02375,-1.70401) -- (-1.02375,0.91754);
\draw[black!65,thin,densely dashed] (-1.02375,0.91754) -- (-0.55125,0.79655);
\draw[black!65,thin,densely dashed] (-1.02375,0.91754) -- (0.55125,1.82500);
\draw[black!65,thin,densely dashed] (0.55125,-0.79655) -- (1.02375,-0.91754);
\draw[black!65,thin,densely dashed] (0.55125,-0.79655) -- (0.55125,1.82500);
\draw[black!65,thin,densely dashed] (0.55125,1.82500) -- (1.02375,1.70401);
\draw[black!65,thin,densely dashed] (-0.55125,-1.82500) -- (1.02375,-0.91754);
\draw[black!65,thin,densely dashed] (-0.55125,-1.82500) -- (-0.55125,0.79655);
\draw[black!65,thin,densely dashed] (-0.55125,0.79655) -- (1.02375,1.70401);
\draw[black!65,thin,densely dashed] (1.02375,-0.91754) -- (1.02375,1.70401);
\filldraw[fill=cutpink,draw=black!80,line width=.48pt] (1.02375,0.65539) -- (0.55125,1.30069) -- (0.23625,1.64351) -- (0.39375,1.34102) -- cycle;
\filldraw[fill=gray!27,draw=black!80,line width=.48pt] (0.39375,1.34102) -- (-0.23625,0.97804) -- (-0.55125,0.27224) -- (-0.55125,-0.77638) -- (0.07875,-1.46202) -- (0.70875,-1.09903) -- (1.02375,-0.39323) -- (1.02375,0.65539) -- cycle;
\filldraw[fill=cutpink,draw=black!80,line width=.48pt] (-0.55125,-0.77638) -- (-1.02375,-1.17970) -- (-0.70875,-1.52251) -- (0.07875,-1.46202) -- cycle;
\filldraw[fill=gray!27,draw=black!80,line width=.48pt] (0.23625,1.64351) -- (-0.39375,1.28052) -- (-0.23625,0.97804) -- (0.39375,1.34102) -- cycle;
\filldraw[fill=gray!27,draw=black!80,line width=.48pt] (-0.55125,0.27224) -- (-1.02375,-0.13108) -- (-1.02375,-1.17970) -- (-0.55125,-0.77638) -- cycle;
\filldraw[fill=cutpink,draw=black!80,line width=.48pt] (-0.39375,1.28052) -- (-1.02375,-0.13108) -- (-0.55125,0.27224) -- (-0.23625,0.97804) -- cycle;
\draw[black!36,densely dashed,line width=.3pt] (0.55125,0.25207) -- (0.55125,1.30069);
\draw[black!36,densely dashed,line width=.3pt] (0.55125,0.25207) -- (-0.07875,-1.15953);
\draw[black!36,densely dashed,line width=.3pt] (0.55125,0.25207) -- (1.02375,-0.39323);
\draw[black!36,densely dashed,line width=.3pt] (-0.70875,-1.52251) -- (-0.07875,-1.15953);
\draw[black!36,densely dashed,line width=.3pt] (-0.07875,-1.15953) -- (0.70875,-1.09903);
\draw[black,line width=.45pt] (-1.02375,-1.70401) -- (-0.55125,-1.82500);
\draw[black,line width=.45pt] (-1.02375,-1.70401) -- (-1.02375,0.91754);
\draw[black,line width=.45pt] (-1.02375,0.91754) -- (-0.55125,0.79655);
\draw[black,line width=.45pt] (-1.02375,0.91754) -- (0.55125,1.82500);
\draw[black,line width=.45pt] (0.55125,1.82500) -- (1.02375,1.70401);
\draw[black,line width=.45pt] (-0.55125,-1.82500) -- (1.02375,-0.91754);
\draw[black,line width=.45pt] (-0.55125,-1.82500) -- (-0.55125,0.79655);
\draw[black,line width=.45pt] (-0.55125,0.79655) -- (1.02375,1.70401);
\draw[black,line width=.45pt] (1.02375,-0.91754) -- (1.02375,1.70401);
\begin{scope}[shift={(-2.6,-1.93)}]
\draw[-{Stealth[length=2.0pt]},black!70,line width=.3pt] (0,0)--(0.4077,-0.1044) node[font=\scriptsize,inner sep=1pt,anchor=west] {$x$};
\draw[-{Stealth[length=2.0pt]},black!70,line width=.3pt] (0,0)--(0.2718,0.1566) node[font=\scriptsize,inner sep=1pt,anchor=west] {$y$};
\draw[-{Stealth[length=2.0pt]},black!70,line width=.3pt] (0,0)--(0.0000,0.4524) node[font=\scriptsize,inner sep=1pt,anchor=east] {$z$};
\end{scope}
\node[font=\normalsize] at (0,2.02) {$P_{13}$};
\end{tikzpicture}%
}
\end{minipage}
\hfill\mbox{}
\par\vfill
\end{minipage}
\caption{The thirteen ancestral polytopes $P_1,\ldots,P_{13}$.
In each panel, the wireframe outlines the original box $B$.
The visible coordinate facets are shaded gray and the visible
diagonal facets pale pink. All panels use the same projection.}
\label{fig:ancestral-gallery}
\end{figure}

\begin{theorem}\label{thm:13ancestral}
The normal fans of ancestral polytopes in $\mathscr P$
have exactly $13$ lattice-isomorphism classes,
represented by $\Sigma_1,\ldots,\Sigma_{13}$ in
Table~\ref{tab:ancestral-fans}.
Corresponding Delzant polytopes $P_1,\ldots,P_{13}$
are illustrated in Figure~\ref{fig:ancestral-gallery}.
Each $\Sigma_i$ is realized by a polytope $P_\alpha$
associated with a Seifert integral homology sphere
$\Sigma(p_1,\ldots,p_6)$ and an admissible label
$\underline\ell$ satisfying $0<\ell_s<p_s$ for $1\le s\le6$.
\end{theorem}

\begin{proof}
Geometrically, we view $B$ as a solid block cut by the
four diagonal planes, retaining the intersection $B\cap\Delta$.
An $r$-vertex cut means that the corresponding plane removes
exactly $r$ vertices of the original box $B$.
We enumerate the cuts up to the $24$ affine symmetries of
$\Delta$, generated by coordinate permutations and
complementing two coordinates in $1$.
Their linear parts induce lattice isomorphisms of normal fans.
For completeness, the enumeration uses the following finite rule.
After a small perturbation preserving all cuts and a permutation
of coordinates, assume $\delta_1<\delta_2<\delta_3$ and
$\delta_3\ne\delta_1+\delta_2$, where $\delta_i=b_i-a_i$.
For each maximizing vertex $m_j$, the removed vertices are exactly
those $v_S$ for which
$\sum_{i\in S}\delta_i<\phi_j(m_j)$.
There are only two orders of these eight subset sums, according
as $\delta_3$ is smaller or larger than $\delta_1+\delta_2$.
We take the initial segments of these orders, require the four
removed sets to be disjoint, and test the ancestral condition.
The retained box vertices and the diagonal intersections with box
edges determine all maximal cones.

If no diagonal plane is active, we obtain $P_2$.
With one active diagonal plane, the ancestral cases remove
two vertices, four coplanar vertices, or seven vertices.
Up to these symmetries, they give $P_6,P_3,P_1$, respectively.

For two active diagonal planes, we apply
Lemma~\ref{lem:cutting-rules}.
The essential restrictions are that their removed vertex
sets are disjoint and their maximizing vertices are never
opposite vertices of $B$.
Together with the ancestral condition, these exclude odd
removal counts. For example, a one-vertex cut produces a triangular facet
excluded by the ancestral condition, and
Lemma~\ref{lem:cutting-rules}\textup{(ii)--(iii)}
ensures that the second cut does not alter this facet.
A three-vertex cut leaves a triangular coordinate facet,
as in Example~\ref{ex:nonancestral-three-vertices}.
By Lemma~\ref{lem:cutting-rules}\textup{(ii)} and the
ancestral condition, the second plane must remove the
fourth vertex of the same coordinate facet of $B$.
If it removes exactly two vertices, then
Lemma~\ref{lem:cutting-rules}\textup{(v)} forces them to
be the endpoints of a shortest edge, whose other endpoint
has already been removed, contradicting \textup{(ii)}.
If it removes three to five vertices, disjointness of the
removed sets forces its maximizing vertex to be opposite
the first maximizing vertex, contrary to the observation
in the proof of Lemma~\ref{lem:cutting-rules}\textup{(vi)}.
The remaining patterns are
$(2,2)$, $(2,4)$, $(2,6)$, and $(4,4)$.
Each of the first two gives two cases, namely $P_9,P_{10}$
and $P_7,P_8$; the latter two give $P_5$ and $P_4$.

With three active diagonal planes, the remaining patterns
are $(2,2,4)$ and $(2,2,2)$, giving $P_{11}$ and $P_{12}$.
With four active planes, the pattern is $(2,2,2,2)$,
giving $P_{13}$.
The subset-sum rule gives exactly the thirteen fans in
Table~\ref{tab:ancestral-fans}.
Each is ancestral by Definition~\ref{def:ancestral}.
They are pairwise lattice-nonisomorphic: a lattice isomorphism
must send an ordered lattice basis from a maximal cone to one
from a maximal cone of the target. Checking these finitely many
maps against the listed cones distinguishes all thirteen fans.

For realization, take
$(p_1,\ldots,p_6)=(1009,1013,1019,1021,1031,1033)$.
The labels in Table~\ref{tab:ancestral-fans} satisfy
\eqref{eq:labels} and \eqref{eq:SU2-admissibility}.
Substitution into \eqref{eq:diagonal-bounds} and
\eqref{eq:supports} gives the corresponding maximal cones
in the table.
\end{proof}

In Table~\ref{tab:ancestral-fans}, $k$ denotes the number of
active diagonal planes. The entry $\phi_j:c_j$ means that
exactly $c_j$ vertices of $B$ lie in the half-space $\phi_j>0$.
The supporting planes and their primitive inward normals are
given in \eqref{eq:supports} and \eqref{eq:ten-rays}, respectively.
We list the ray generators by their indices and the maximal
cones by triples of indices. For example, in the first row,
$0356$ lists the generators $u_0,u_3,u_5,u_6$, and $035$
denotes the cone $\cone(u_0,u_3,u_5)$.
For each fan $\Sigma_i$, the last column gives an admissible
label $\underline\ell^{(i)}$ realizing it.
We write $X_i=X_{\Sigma_i}$ for $1\le i\le13$.

\begingroup
\small
\setlength{\tabcolsep}{3pt}
\renewcommand{\arraystretch}{1.25}
\begin{longtable}{|c|c|l|l|l|l|}
\caption{The thirteen ancestral normal fans and admissible labels
for $(p_1,\ldots,p_6)=(1009,1013,1019,1021,1031,1033)$.}
\label{tab:ancestral-fans}\\
\hline
Fan & $k$ & Cuts $\phi_j:c_j$ & Ray generators
& Maximal cones & $\underline\ell^{(i)}$\\
\hline
\endfirsthead

\hline
Fan & $k$ & Cuts $\phi_j:c_j$ & Ray generators
& Maximal cones & $\underline\ell^{(i)}$\\
\hline
\endhead

\hline
\endfoot

$\Sigma_1$ & $1$ & $\phi_6:7$ & $0356$
& $\begin{gathered}
035\ 036\ 056\ 356
\end{gathered}$
& $(756,126,254,128,258,130)$\\
\hline

$\Sigma_2$ & $0$ & -- & $012345$
& $\begin{gathered}
024\ 025\ 034\ 035\ 124\ 125\\
134\ 135
\end{gathered}$
& $(504,102,510,102,516,104)$\\
\hline

$\Sigma_3$ & $1$ & $\phi_6:4$ & $013456$
& $\begin{gathered}
034\ 035\ 046\ 056\ 134\ 135\\
146\ 156
\end{gathered}$
& $(720,72,436,292,294,74)$\\
\hline

$\Sigma_4$ & $2$ & $\phi_6:4,\ \phi_7:4$ & $014567$
& $\begin{gathered}
046\ 047\ 056\ 057\ 146\ 147\\
156\ 157
\end{gathered}$
& $(504,56,510,398,172,58)$\\
\hline

$\Sigma_5$ & $2$ & $\phi_6:6,\ \phi_9:2$ & $013569$
& $\begin{gathered}
036\ 039\ 056\ 059\ 136\ 139\\
156\ 159
\end{gathered}$
& $(872,46,370,278,374,282)$\\
\hline

$\Sigma_6$ & $1$ & $\phi_6:2$ & $0123456$
& $\begin{gathered}
025\ 026\ 034\ 035\ 046\ 125\\
126\ 134\ 135\ 146
\end{gathered}$
& $(606,68,408,204,412,206)$\\
\hline

$\Sigma_7$ & $2$ & $\phi_6:4,\ \phi_7:2$ & $0134567$
& $\begin{gathered}
046\ 047\ 056\ 057\ 134\ 135\\
146\ 156\ 347\ 357
\end{gathered}$
& $(652,178,480,360,182,60)$\\
\hline

$\Sigma_8$ & $2$ & $\phi_6:4,\ \phi_7:2$ & $0134567$
& $\begin{gathered}
035\ 037\ 046\ 047\ 056\ 135\\
137\ 146\ 147\ 156
\end{gathered}$
& $(624,48,486,388,246,148)$\\
\hline

$\Sigma_9$ & $2$ & $\phi_6:2,\ \phi_9:2$ & $01234569$
& $\begin{gathered}
025\ 026\ 034\ 039\ 046\ 059\\
125\ 126\ 134\ 139\ 146\ 159
\end{gathered}$
& $(756,84,510,256,516,258)$\\
\hline

$\Sigma_{10}$ & $2$ & $\phi_6:2,\ \phi_7:2$ & $01234567$
& $\begin{gathered}
025\ 026\ 035\ 037\ 046\ 047\\
125\ 126\ 135\ 137\ 146\ 147
\end{gathered}$
& $(504,64,510,320,322,194)$\\
\hline

$\Sigma_{11}$ & $3$
& $\begin{gathered}
\phi_6:4,\ \phi_7:2\\
\phi_9:2
\end{gathered}$
& $01345679$
& $\begin{gathered}
046\ 047\ 056\ 057\ 146\ 149\\
156\ 159\ 347\ 349\ 357\ 359
\end{gathered}$
& $(714,212,510,426,300,44)$\\
\hline

$\Sigma_{12}$ & $3$
& $\begin{gathered}
\phi_6:2,\ \phi_7:2\\
\phi_8:2
\end{gathered}$
& $012345678$
& $\begin{gathered}
026\ 028\ 035\ 037\ 046\ 047\\
058\ 126\ 128\ 135\ 137\ 146\\
147\ 158
\end{gathered}$
& $(416,60,420,300,424,304)$\\
\hline

$\Sigma_{13}$ & $4$
& $\begin{gathered}
\phi_6:2,\ \phi_7:2\\
\phi_8:2,\ \phi_9:2
\end{gathered}$
& $0123456789$
& $\begin{gathered}
026\ 028\ 037\ 039\ 046\ 047\\
058\ 059\ 126\ 128\ 137\ 139\\
146\ 147\ 158\ 159
\end{gathered}$
& $(504,72,510,364,516,368)$\\

\end{longtable}
\endgroup

The fans $\Sigma_7$ and $\Sigma_8$ have the same rays
but different maximal cones.
Figure~\ref{fig:ancestral-gallery} shows the Delzant polytopes
$P_1,\ldots,P_{13}$ in the same order as the corresponding
normal fans in Table~\ref{tab:ancestral-fans}.

\FloatBarrier

\subsection{Closure under star assemblies and subdivisions}

Write $[\Gamma]$ for the lattice-isomorphism class of a fan
$\Gamma$, and set
\[
 \Sigma=\{[\Sigma_P]:P\in\mathscr P\},
 \qquad
 \Sigma_A=\{[\Sigma_1],\ldots,[\Sigma_{13}]\},
\]
where $\Sigma_1,\ldots,\Sigma_{13}$ are listed in
Table~\ref{tab:ancestral-fans}.
By Theorem~\ref{thm:13ancestral}, $\Sigma_A$ consists
precisely of the ancestral classes in $\Sigma$.
We use the two star operations of
Definition~\ref{def:star-operations} and the set
$\cU$ in \eqref{eq:ten-rays} in the following proposition.

\begin{lemma}\label{lem:fan-realization}
Let $Q$ be a $3$-dimensional Delzant polytope whose
primitive inward facet normals belong to $\cU$.
Suppose that its facets with normals in
$\{u_6,u_7,u_8,u_9\}$ are pairwise disjoint.
Then there exist a Seifert integral homology sphere
$Y=\Sigma(p_1,\ldots,p_6)$ and an admissible label
$\underline\ell$, with $0<\ell_s<p_s$ for every $s$,
such that
\[
 [\Sigma_Q]=[\Sigma_{P_\alpha}]\in\Sigma,
 \qquad
 \alpha_s=\frac{\pi\ell_s}{p_s}.
\]
\end{lemma}
\begin{proof}
Write
\[
 Q=\{\xi:\langle\xi,u_j\rangle\ge h_j,\ 0\le j\le9\}.
\]
For each normal that does not occur as a facet normal,
choose $h_j$ so that its inequality is strict on $Q$.
Since $u_6+u_7+u_8+u_9=0$ and $Q$ has an interior point,
$H=h_6+h_7+h_8+h_9<0$.
An affine change $\xi=t+c\eta$, with $c=-H/2>0$,
therefore makes the four diagonal supports $0,0,0,-2$.
The new polytope $\widetilde Q$ lies in $\Delta$;
see Figure~\ref{fig:tetrahedron}.
Note that translating and scaling preserve its normal fan.

Every point of $\Delta$ on the boundary of $[0,1]^3$
lies on two diagonal planes.
The diagonal facets are disjoint, and the added
inequalities are strict on $\widetilde Q$.
Hence $\widetilde Q\subset(0,1)^3$.
Keeping the existing coordinate bounds and adding
strict bounds where needed, we obtain
\[
 \widetilde Q=B\cap\Delta,\qquad
 B=\prod_{i=1}^3[a_i,b_i],\qquad 0<a_i<b_i<1.
\]

Set
\[
 \lambda_{2i-1}=\frac{b_i+a_i}{2},
 \qquad
 \lambda_{2i}=\frac{b_i-a_i}{2},
 \qquad 1\le i\le3.
\]
These numbers lie in $(0,1)$ and give the bounds
$a_i,b_i$ in \eqref{eq:diagonal-bounds}.
They also satisfy \eqref{eq:SU2-admissibility}, with
$\ell_s/p_s$ replaced by $\lambda_s$.
Grouping its six terms into three pairs reduces the inequalities
to $a_i<b_j+b_k$ for $\{i,j,k\}=\{1,2,3\}$ and
$a_1+a_2+a_3<2$.
These follow from the strict inequalities at an interior point
of $B\cap\Delta$.

Since $\widetilde Q$ is simple and the added inequalities
are strict, sufficiently small changes of $\lambda$
preserve its normal fan.
The strict admissibility inequalities also remain true.
Choose distinct sufficiently large odd primes $p_s$
and even integers $0<\ell_s<p_s$ so that
$\ell_s/p_s$ is sufficiently close to $\lambda_s$.
Then $\underline\ell$ is admissible, and
$\alpha_s=\pi\ell_s/p_s$ gives
\[
 P_\alpha\in\mathscr P,\qquad
 \Sigma_{P_\alpha}=\Sigma_Q.
\]
Thus $[\Sigma_Q]\in\Sigma$.
\end{proof}

\begin{proposition}\label{prop:closure}
Let $P\in\mathscr P$ and put $\Gamma=\Sigma_P$.
\begin{enumerate}[label=\textup{(\roman*)}]
\item
If $\widehat\Gamma$ is obtained from $\Gamma$ by a
star assembly, then $[\widehat\Gamma]\in\Sigma$.

\item
If $\Gamma'$ is obtained from $\Gamma$ by a star
subdivision at a maximal cone, and the primitive
generator of its new ray belongs to $\cU$, then
$[\Gamma']\in\Sigma$.
\end{enumerate}
Consequently, every class in $\Sigma$ is represented
by a fan obtained from an ancestral fan in $\Sigma_A$
by successive star subdivisions at maximal cones.
The corresponding toric varieties are obtained from
the ancestral toric varieties by successive blow-ups
at torus fixed points.
\end{proposition}

\begin{proof}
By \cite[Corollaries~2.20--2.21]{PS}, either operation
gives a $3$-dimensional Delzant polytope $Q$
with the required normal fan.
Its primitive inward facet normals lie in $\cU$:
star assembly removes one ray, while star subdivision
adds a ray whose primitive generator belongs to $\cU$
by assumption.

Put $\mathcal D=\{u_6,u_7,u_8,u_9\}$.
Two facets meet if and only if their normal rays
lie in a common maximal cone.
Thus each maximal cone of $\Gamma$ contains at most
one ray with primitive generator in $\mathcal D$.
We check that both operations preserve this property.

For star assembly, each pair of rays in the new
maximal cone already occurs together in one of the
replaced cones.
The property therefore remains true.
For star subdivision, only pairs containing the new
ray need to be checked.
If the new generator is coordinate, the property
is unchanged.
If it is diagonal, the three old generators must
all be coordinate.
Otherwise, exactly one would be diagonal and the
other two would be coordinate vectors in different
directions.
Their sum would have exactly one odd coordinate,
whereas every vector in $\mathcal D$ has three.
Hence each new maximal cone again contains at most
one diagonal ray.

The diagonal facets of $Q$ are therefore pairwise
disjoint.
Lemma~\ref{lem:fan-realization} proves
\textup{(i)} and \textup{(ii)}.

Now apply star assemblies as long as possible.
By \textup{(i)}, all resulting classes remain in $\Sigma$.
Each assembly removes one ray, so the process ends
at an ancestral class in $\Sigma_A$.
Reversing the sequence gives the required star
subdivisions.
The assertion about toric varieties follows from
\cite[Proposition~3.3.15]{CLS}.
\end{proof}

\section{Diffeomorphism classification}\label{sec:classification}

\subsection{The seven diffeomorphism types and their projective models from ancestral polytopes}
\label{sec:seven}
\label{sec:projective-models}

For the ancestral fans in Table~\ref{tab:ancestral-fans},
put $X_i=X_{\Sigma_i}$.
All manifolds below carry their complex orientations.

\begin{proposition}\label{prop:7}\label{prop:projective-models}
There are orientation-preserving diffeomorphisms
\begin{equation}\label{eq:projective-base-identification}
 \begin{aligned}
 Z_{-2}&\cong X_1,\\
 Z_{-1}&\cong X_2\cong X_4,\\
 Z_1&\cong X_3\cong X_5,\\
 Z_2&\cong X_6\cong X_7\cong X_8,\\
 Z_3&\cong X_9\cong X_{10}\cong X_{11},\\
 Z_4&\cong X_{12},\\
 Z_5&\cong X_{13},
 \end{aligned}
\end{equation}
where the models $Z_j$ are defined in
\eqref{eq:projective-models}.
These seven models are pairwise non-homeomorphic.
\end{proposition}

\begin{proof}
For a closed oriented $6$-manifold $X$ with torsion-free
integral cohomology, put $r=b_2(X)$ and choose an ordered
integral basis $e_1,\ldots,e_r$ of $H^2(X;\Z)$.
For $x=(x_1,\ldots,x_r)\in\Z^r$, define
\begin{equation}\label{eq:QLdef}
 Q_X(x)=\int_X\left(\sum_{a=1}^r x_a e_a\right)^3,
 \qquad
 L_X(x)=\int_Xp_1(X)\left(\sum_{a=1}^r x_a e_a\right),
\end{equation}
where $p_1(X)=p_1(TX)$ is the first Pontryagin class.
For closed simply-connected spin $6$-manifolds with
torsion-free integral cohomology and $H^3=0$, the
Wall--Jupp classification determines the oriented
diffeomorphism type from $(Q_X,L_X)$ up to a simultaneous
change of basis in $\GL(r,\Z)$
\cite{Wall, Jupp}; see also \cite[\S1.1, Theorem~1]{OV}.

We first check these hypotheses.
Every $X_P$, $P\in\mathscr P$, is closed and simply-connected, with torsion-free integral cohomology
concentrated in even degrees
\cite[Theorems~12.1.10 and 12.4.4]{CLS}.
If $P$ has $m$ facets, the divisor relations give
\begin{equation}\label{eq:betti-facets}
 b_2(X_P)=m-3.
\end{equation}
An oriented smooth manifold is spin if and only if
its second Stiefel--Whitney class vanishes.
For a complex manifold, this class is the reduction
of the first Chern class modulo $2$.
Let $R$ index the rays of $\Sigma_P$, and let
$d_q\in H^2(X_P;\Z)$ be the divisor class corresponding
to the ray generated by $u_q$.
The toric Euler sequence gives
$c_1(X_P)=\sum_{q\in R}d_q$
\cite[Theorem~8.1.6]{CLS}.
Every vector in $\cU$ has odd coordinate sum.
The divisor relation for $(1,1,1)$ therefore gives
\[
 c_1(X_P)=\sum_{q\in R}d_q
 \equiv
 \sum_{q\in R}\langle(1,1,1),u_q\rangle d_q
 =0\pmod2.
\]
Thus $X_P$ is spin.

For the chosen line bundles $L_j$, the projective bundle
formulas \cite[Proposition~15 and its proof]{OV} show
that each $Z_j$, $0\le j\le5$, is a closed, simply-connected spin $6$-manifold with torsion-free integral
cohomology concentrated in even degrees.
Here we apply the formulas to
$(\mathcal O_{S_j}\oplus L_j)^*$ to match our quotient
convention.

Let $\mathcal O_{Z_j}(1)$ be the tautological quotient
line bundle, and put $u=c_1(\mathcal O_{Z_j}(1))$.
We omit pullbacks from $S_j$.
The same formulas give
\begin{equation}\label{eq:projective-ring}
 H^*(Z_j;\Z)
 =
 H^*(S_j;\Z)[u]/(u^2-\lambda_j u).
\end{equation}
In the basis $(u,h_j,e_{j,1},\ldots,e_{j,j})$, we have
\begin{equation}\label{eq:projective-QL}
 \begin{aligned}
 Q_{Z_j}(t,a,b_1,\ldots,b_j)
 &=3t\left(a^2-\sum_{k=1}^j b_k^2\right)
   +3t^2\left(a+\sum_{k=1}^j b_k\right)
   +(1-j)t^3,\\
 L_{Z_j}(t,a,b_1,\ldots,b_j)
 &=4(1-j)t,
 \end{aligned}
\end{equation}
where $(t,a,b_1,\ldots,b_j)\in\Z^{j+2}$.
The same hypotheses hold for
$Z_{-2}=\CP^3$ and $Z_{-1}=(\CP^1)^3$.
In their standard bases,
\[
 (Q_{Z_{-2}},L_{Z_{-2}})=(x_1^3,4x_1),
 \qquad
 (Q_{Z_{-1}},L_{Z_{-1}})=(6x_1x_2x_3,0).
\]

We compute $(Q_{X_i},L_{X_i})$ from the
Jurkiewicz--Danilov presentation and the toric Euler
sequence \cite[Theorems~12.4.4 and 8.1.6]{CLS}.
Table~\ref{tab:wall} records the resulting identifications
with the models $Z_j$.
Put $n_i=b_2(X_i)$.
If $I_i=(r_1,\ldots,r_{n_i})$, the coordinates
$x\in\Z^{n_i}$ refer to the basis
$(d_{r_1},\ldots,d_{r_{n_i}})$.
The indices in $I_i$ are those outside the
lexicographically least maximal cone, listed in
increasing order.
For each row with model $Z_j$, the displayed substitution
satisfies
\[
 A_i\in\GL(n_i,\Z),\qquad
 Q_{X_i}(x)=Q_{Z_j}(A_ix),\qquad
 L_{X_i}(x)=L_{Z_j}(A_ix).
\]
Then the Wall--Jupp classification gives the orientation-preserving diffeomorphisms in
\eqref{eq:projective-base-identification}.

To distinguish the seven models, define
\begin{equation}\label{eq:s}
 s(X)=\rank_{\F_2}\bigl(
 H^2(X;\F_2)\longrightarrow H^4(X;\F_2),
 \ a\longmapsto a^2\bigr).
\end{equation}
The squaring map is linear over $\F_2$.
Its rank is an invariant of the unoriented
homeomorphism type.
We have $s(Z_{-2})=1$ and $s(Z_{-1})=0$.
For $1\le j\le5$, \eqref{eq:projective-ring} gives
$s(Z_j)=2$: the squares of base classes span
$H^4(S_j;\F_2)$, and $u^2=\lambda_j u$ is nonzero
in the complementary summand $uH^2(S_j;\F_2)$.
The second Betti numbers distinguish the models
except for $Z_{-1}$ and $Z_1$.
Their different values of $s$ distinguish these two.
Thus the seven models are pairwise non-homeomorphic.
\end{proof}

\begingroup
\footnotesize
\setlength{\tabcolsep}{3pt}
\renewcommand{\arraystretch}{1.3}
\begin{longtable}{|c|c|c|l|c|}
\caption{Identifications of the thirteen ancestral
manifolds with the seven models.
Each substitution satisfies
$Q_{X_i}=Q_{Z_j}\circ A_i$ and
$L_{X_i}=L_{Z_j}\circ A_i$.
For $j\ge1$, the target coordinates are
$(t,a,b_1,\ldots,b_j)$.}
\label{tab:wall}\label{tab:matrices}
\label{tab:projective-changes}\label{tab:modtwo}\\
\hline
$X_i$ & Model & $I_i$ & $A_ix$ & $(b_2,s)$\\
\hline
\endfirsthead

\hline
$X_i$ & Model & $I_i$ & $A_ix$ & $(b_2,s)$\\
\hline
\endhead

\hline
\endfoot

$X_1$ & $Z_{-2}$ & $(6)$
& $x_1$ & $(1,1)$\\
\hline

$X_2$ & $Z_{-1}$ & $(1,3,5)$
& $(x_1,x_2,x_3)$ & $(3,0)$\\
\hline

$X_3$ & $Z_1$ & $(1,5,6)$
& $(x_1,-x_2-x_3,x_3)$ & $(3,2)$\\
\hline

$X_4$ & $Z_{-1}$ & $(1,5,7)$
& $(x_1,x_2,x_2+x_3)$ & $(3,0)$\\
\hline

$X_5$ & $Z_1$ & $(1,5,9)$
& $(-x_1,x_1+x_2-x_3,-x_2)$ & $(3,2)$\\
\hline

$X_6$ & $Z_2$ & $(1,3,4,6)$
& $\begin{aligned}
 (&x_1,-x_1+x_2+x_4,x_1-x_4,\\[-2pt]
  &x_1-x_2+x_3-x_4)
\end{aligned}$ & $(4,2)$\\
\hline

$X_7$ & $Z_2$ & $(1,3,5,7)$
& $(x_3,-x_2-x_3,x_2-x_4,-x_1+x_2+x_3)$
& $(4,2)$\\
\hline

$X_8$ & $Z_2$ & $(1,4,6,7)$
& $(x_1,-x_3,x_3-x_2,x_2-x_4)$ & $(4,2)$\\
\hline

$X_9$ & $Z_3$ & $(1,3,4,6,9)$
& $\begin{aligned}
 (&x_1,-x_3-x_5,-x_2+x_3+x_5,\\[-2pt]
  &x_1+x_3-x_4,x_5)
\end{aligned}$ & $(5,2)$\\
\hline

$X_{10}$ & $Z_3$ & $(1,3,4,6,7)$
& $\begin{aligned}
 (&x_1,x_5,x_1+x_3-x_4,\\[-2pt]
  &x_2-x_5,x_1-x_3+x_5)
\end{aligned}$ & $(5,2)$\\
\hline

$X_{11}$ & $Z_3$ & $(1,3,5,7,9)$
& $\begin{aligned}
 (&x_3,x_2,x_2-x_4,\\[-2pt]
  &x_5-x_1-x_2,x_1-x_2)
\end{aligned}$ & $(5,2)$\\
\hline

$X_{12}$ & $Z_4$ & $(1,3,4,5,7,8)$
& $\begin{aligned}
 (&x_1,x_2+x_3+x_6,x_4-x_2-x_6,\\[-2pt]
  &x_2+x_3-x_5,-x_3-x_6,-x_3)
\end{aligned}$ & $(6,2)$\\
\hline

$X_{13}$ & $Z_5$ & $(1,3,4,5,7,8,9)$
& $\begin{aligned}
 (&x_1,-x_2-x_4,x_2+x_3-x_5,x_2-x_3,\\[-2pt]
  &x_4-x_6,x_7-x_2-x_4,x_4)
\end{aligned}$ & $(7,2)$\\

\end{longtable}
\endgroup

For later use, we also record the orientation-preserving
diffeomorphism
\begin{equation}\label{eq:projective-cp3-blowup}
 Z_0=\mathbb P_{\CP^2}(\mathcal O\oplus\mathcal O(1))
 \cong\Bl_{\mathrm{pt}}\CP^3.
\end{equation}
Indeed, put $\widehat X=\Bl_{\mathrm{pt}}\CP^3$.
Point blow-up preserves simple connectivity and
odd-degree cohomology, and adds one free generator
in each of degrees $2$ and $4$.
The blow-up formulas \cite[Proposition~13]{OV} give
$w_2(\widehat X)=0$ and
\[
 Q_{\widehat X}(r,s)=r^3+s^3,\qquad
 L_{\widehat X}(r,s)=4(r+s),
\]
in the basis given by the pullback of the hyperplane
class and the exceptional divisor class.
The integral change of variables
$(r,s)=(t+a,-a)$ identifies these forms with those
of $Z_0$ in \eqref{eq:projective-QL}.
The Wall--Jupp classification then gives
\eqref{eq:projective-cp3-blowup}.

\subsection{The twenty-seven diffeomorphism types}
\label{sec:27}

For the models in
Proposition~\ref{prop:projective-models}, put
\[
 Z_{j,k}=\Bl_{\mathrm{pt}}^{\,k}Z_j,
 \qquad j\in\{-2,-1,1,2,3,4,5\},\quad k\ge0.
\]
In addition to $s$ in \eqref{eq:s}, we use the following
invariant of the mod-$2$ cohomology ring.
For a closed connected $6$-manifold $X$, put
$V=H^2(X;\F_2)$ and define
\begin{equation}\label{eq:nu}
 B_a^X(b,c)=\langle a\smile b\smile c,[X]_2\rangle,
 \qquad
 \nu(X)=\#\{a\in V:\rank_{\F_2}B_a^X=1\}.
\end{equation}
Here $B_a^X:V\times V\to\F_2$ is a bilinear form and
$[X]_2$ is the mod-$2$ fundamental class.
Thus $\nu$ is an invariant of the unoriented
homeomorphism type.

\begin{lemma}\label{lem:blowup-invariants}
For the models $Z_{j,k}$, there are
orientation-preserving diffeomorphisms
\[
 Z_{j,k}\cong Z_j\#k\,\overline{\CP}^{\,3}.
\]
Moreover,
\begin{equation}\label{eq:blowup-invariants}
 \begin{aligned}
 b_2(Z_{j,k})&=b_2(Z_j)+k,\\
 s(Z_{j,k})&=s(Z_j)+k,\\
 \nu(Z_{j,k})&=\nu(Z_j)+k.
 \end{aligned}
\end{equation}
\end{lemma}

\begin{proof}
A point blow-up of a complex threefold has the oriented
diffeomorphism type $X\#\overline{\CP}^{\,3}$
\cite[\S2, proof of Lemma~2.2]{McDuffBlowup}.
It therefore suffices to consider one blow-up
$\widehat X=\Bl_{\mathrm{pt}}X$.
The connected-sum description gives
\[
 H^2(\widehat X;\F_2)
 =
 H^2(X;\F_2)\oplus\F_2e.
\]
Mixed products between the two summands vanish,
and $\langle e^3,[\widehat X]_2\rangle=1$.
Thus $b_2$ and the rank of the squaring map each
increase by $1$.
For $a\in H^2(X;\F_2)$ and $t\in\F_2$, we also have
\[
 B^{\widehat X}_{a+te}=B_a^X\oplus(t).
\]
The cohomology rings of the models $Z_j$ are generated
in degree $2$, and point blow-up preserves this property.
Poincar\'e duality therefore gives $B_a^X=0$ if and
only if $a=0$.
Hence the rank-$1$ forms on $\widehat X$ consist of
those with $\rank B_a^X=1$ and $t=0$, together with
$a=0$ and $t=1$.
This proves $\nu(\widehat X)=\nu(X)+1$.
Iteration proves the lemma.
\end{proof}

The cohomology rings in the preceding subsection give
\[
 \nu(Z_{-2})=1,\qquad
 \nu(Z_j)=0
 \quad\bigl(j\in\{-1,1,2,3,4,5\}\bigr).
\]
Together with Table~\ref{tab:wall} and
Lemma~\ref{lem:blowup-invariants}, these values determine
the invariants of every $Z_{j,k}$.

\begin{theorem}\label{thm:27toric}
The manifolds $X_P$, $P\in\mathscr P$, represent exactly
the following oriented diffeomorphism types:
\begin{equation}\label{eq:upperk}
 Z_{j,k},\qquad
 j\in\{-2,-1,1,2,3,4,5\},\qquad
 0\le k\le7-b_2(Z_j).
\end{equation}
These are $27$ pairwise non-homeomorphic manifolds.
Each occurs as a $6$-dimensional representation component
of a Seifert integral homology sphere with six exceptional fibers.
\end{theorem}

\begin{proof}
By Propositions~\ref{prop:closure} and
\ref{prop:projective-models}, and
Lemma~\ref{lem:blowup-invariants}, every $X_P$ is
orientation-preservingly diffeomorphic to some $Z_{j,k}$.
Since the facet normals of $P$ belong to the
$10$-element set $\cU$, \eqref{eq:betti-facets} gives
\[
 b_2(Z_j)+k=b_2(X_P)\le10-3=7.
\]
This proves the upper bound in \eqref{eq:upperk}. Each step in the subdivision sequences of
Table~\ref{tab:chains} satisfies the hypotheses of
Proposition~\ref{prop:closure}\textup{(ii)}.
Applying this proposition successively realizes every
initial segment by a polytope in $\mathscr P$.
Since the sequences attain the bounds in
\eqref{eq:upperk}, every listed type occurs for
admissible Seifert data. The triples $(b_2,s,\nu)$ in Table~\ref{tab:27} are
pairwise distinct for the $27$ listed manifolds,
so these manifolds are pairwise non-homeomorphic.
\end{proof}

\begin{table}[!htbp]
\centering
\footnotesize
\setlength{\tabcolsep}{4pt}
\renewcommand{\arraystretch}{1.3}
\begin{tabular}{|c|c|c|l|c|}
\hline
Base & Initial fan & $k_{\max}$
& Subdivision sequence & $(b_2,s,\nu)(Z_{j,k})$\\
\hline

$Z_{-2}$ & $\Sigma_1$ & $6$
& $\begin{gathered}
1:356,\quad 9:135,\quad 2:056,\\
8:025,\quad 4:036,\quad 7:034
\end{gathered}$
& $(k+1,k+1,k+1)$\\
\hline

$Z_{-1}$ & $\Sigma_2$ & $4$
& $\begin{gathered}
6:124,\quad 7:034,\\
8:025,\quad 9:135
\end{gathered}$
& $(k+3,k,k)$\\
\hline

$Z_1$ & $\Sigma_3$ & $4$
& $\begin{gathered}
2:056,\quad 8:025,\\
9:135,\quad 7:034
\end{gathered}$
& $(k+3,k+2,k)$\\
\hline

$Z_2$ & $\Sigma_8$ & $3$
& $2:056,\quad 8:025,\quad 9:135$
& $(k+4,k+2,k)$\\
\hline

$Z_3$ & $\Sigma_{11}$ & $2$
& $2:056,\quad 8:025$
& $(k+5,k+2,k)$\\
\hline

$Z_4$ & $\Sigma_{12}$ & $1$
& $9:135$
& $(k+6,k+2,k)$\\
\hline

$Z_5$ & $\Sigma_{13}$ & $0$
& -- & $(7,2,0)$\\
\hline
\end{tabular}
\caption{An entry $r:abc$ denotes the star subdivision
of the current maximal cone $\cone(u_a,u_b,u_c)$
by the new ray generated by $u_r=u_a+u_b+u_c$.
The subdivisions are performed from left to right.}
\label{tab:chains}\label{tab:27}
\end{table}
\FloatBarrier

\begin{proof}[Proof of Theorem~\ref{thm:main}\textup{(ii)}]
For $j\in\{-1,1,2,3,4,5\}$, we have
$b_2(Z_j)=b_2(S_j)+1$, so the bound in
\eqref{eq:upperk} is $k\le6-b_2(S_j)$.
For the remaining family,
\eqref{eq:projective-cp3-blowup} gives
\[
 Z_{-2,0}=\CP^3,\qquad
 Z_{-2,k}\cong\Bl_{\mathrm{pt}}^{\,k-1}Z_0
 \quad(1\le k\le6).
\]
Hence \eqref{eq:upperk} is precisely
\eqref{eq:mainlist}.
The conclusion follows from
Theorem~\ref{thm:27toric}.
\end{proof}

\section{Final remarks}\label{sec:final-remark}

Let $M=\cR_{\underline\ell}(Y)$ be the connected component
associated with an admissible label $\underline\ell$.
As in Lemma~\ref{lem:remove-central}, let
$n=r-t_{\underline\ell}$ be the number of noncentral factors.
By Theorem~\ref{thm:AHLMSS-labels},
\[
 \dim_{\R}M=2(n-3).
\]
For a length vector $\mathbf r=(r_1,\ldots,r_n)\in\R_{>0}^n$,
let
\[
 \mathcal P(\mathbf r)
 =\left\{(v_1,\ldots,v_n)\in(S^2)^n:
 \sum_{i=1}^n r_iv_i=0\right\}\big/\SO(3)
\]
be the Euclidean closed linkage space with edge lengths
$\mathbf r$.
We call $\mathbf r$ \emph{generic} if
\[
 \sum_{i=1}^n\varepsilon_i r_i\ne0
 \qquad\text{for every }
 (\varepsilon_1,\ldots,\varepsilon_n)\in\{\pm1\}^n.
\]

For $n=6$, the $27$ diffeomorphism types in
Theorem~\ref{thm:main} admit the decomposition
\[
 27=
 \underbrace{20}_{\text{Euclidean hexagon types}}
 +
 \underbrace{7}_{b_2=7}.
\]
Indeed, in each row of Table~\ref{tab:chains}, precisely
the member with $k=k_{\max}$ has $b_2=7$.
The remaining $20$ types are exactly those admitting a
realization as generic Euclidean hexagon spaces.

More generally, we have the following characterization
in arbitrary dimensions.

\medskip
\noindent\textbf{Statement.}
\emph{Let $n\ge5$ and let $M$ be a connected component
of $\cR(Y)$ of real dimension $2(n-3)$. Then}
\[
 M\cong_{\mathrm{diff}}\mathcal P(\mathbf r)
 \text{ for some generic }\mathbf r\in\R_{>0}^n
 \quad\Longleftrightarrow\quad b_2(M)\le n.
\]

A proof will be given in our forthcoming work~\cite{LL}.

Finally, Bauer and Okonek~\cite[Proposition~3.4 and Remark~4.2]{BO} provide an approach in algebraic geometry to enumerating candidate diffeomorphism types in arbitrary
dimensions. Their results alone, however, do not distinguish
the seven $6$-dimensional types with $b_2=7$, nor do they
establish that distinct unstable configurations yield
distinct diffeomorphism types in higher dimensions.
\section*{Acknowledgments}

The authors thank Qing Lan,  Zhangju Liu, David Sauzin, and Shanzhong Sun for helpful discussions, as well as Xiaoyi Chen for references.
Y.~Li was partially supported by BNSFC grant No.~JR25001. X.~Liu was partially supported by Science Foundation of Hebei Normal University grant No.~L2025B01 and Science Research Project of Hebei Education Department grant No.~QN2025100.

\section*{Declaration of generative AI use}

During the preparation of this manuscript, the authors used a generative AI tool to to improve the language and presentation
of their original draft and to assist in checking references.
Discussions with the AI tool also helped the authors recognize
the key role of star subdivisions in the classification.
In particular, the reduction to ancestral fans and the
subsequent reconstruction of the remaining fans by successive
star subdivisions provided a simpler and more geometrically
transparent way to establish the completeness of the
classification than the authors' original approach based
on the exhaustive enumeration of normal fans.
The AI tool is not listed as an author; the authors take full responsibility for the entire manuscript.

\appendix
\appendix
\section{Explicit realizations and a Casson invariant}
\label{app:examples}

\subsection{One homology sphere realizing all twenty-seven types}
\label{app:fixed-p}

Take $Y_*=\Sigma(1009,1013,1019,1021,1031,1033)$.
Table~\ref{tab:fixed-p-27} gives one admissible label
for each type in Theorem~\ref{thm:main}, using the
models $Z_j$ in \eqref{eq:projective-models}.
The labels satisfy \eqref{eq:labels} and
\eqref{eq:SU2-admissibility}, and their normal fans
follow the subdivision sequences in Table~\ref{tab:chains}.
Thus all $27$ types occur for this single $Y_*$.
Their Euler characteristics are given by
\[
 \chi(M)=2+2b_2(M),
 \qquad
 \chi(\Bl_{\mathrm{pt}}^{\,k}M)=\chi(M)+2k.
\]

\begin{table}[htbp]
\centering
\begingroup
\footnotesize
\setlength{\tabcolsep}{3pt}
\renewcommand{\arraystretch}{1.18}
\begin{tabular}{|c|c|c||c|c|c|}
\hline
$M$ & $\underline\ell$ & $\chi(M)$
& $M$ & $\underline\ell$ & $\chi(M)$\\
\hline
$\CP^3$
& $(756,126,254,128,258,130)$ & $4$
& $\Bl_{\mathrm{pt}}^{\,2}Z_1$
& $(588,168,340,256,430,172)$ & $12$\\
\hline
$Z_0$
& $(820,64,318,192,322,194)$ & $6$
& $\Bl_{\mathrm{pt}}^{\,3}Z_1$
& $(706,202,408,306,516,206)$ & $14$\\
\hline
$\Bl_{\mathrm{pt}}Z_0$
& $(840,84,340,256,344,258)$ & $8$
& $\Bl_{\mathrm{pt}}^{\,4}Z_1$
& $(630,254,510,382,386,258)$ & $16$\\
\hline
$\Bl_{\mathrm{pt}}^{\,2}Z_0$
& $(808,102,306,204,412,310)$ & $10$
& $Z_2$
& $(624,48,486,388,246,148)$ & $10$\\
\hline
$\Bl_{\mathrm{pt}}^{\,3}Z_0$
& $(756,168,254,170,430,344)$ & $12$
& $\Bl_{\mathrm{pt}}Z_2$
& $(550,92,464,372,282,188)$ & $12$\\
\hline
$\Bl_{\mathrm{pt}}^{\,4}Z_0$
& $(672,226,340,226,458,230)$ & $14$
& $\Bl_{\mathrm{pt}}^{\,2}Z_2$
& $(504,144,436,364,294,222)$ & $14$\\
\hline
$\Bl_{\mathrm{pt}}^{\,5}Z_0$
& $(630,254,382,256,386,258)$ & $16$
& $\Bl_{\mathrm{pt}}^{\,3}Z_2$
& $(588,168,510,426,344,258)$ & $16$\\
\hline
$Z_{-1}$
& $(504,102,510,102,516,104)$ & $8$
& $Z_3$
& $(714,212,510,426,300,44)$ & $12$\\
\hline
$\Bl_{\mathrm{pt}}Z_{-1}$
& $(576,144,436,146,442,148)$ & $10$
& $\Bl_{\mathrm{pt}}Z_3$
& $(672,254,510,426,344,86)$ & $14$\\
\hline
$\Bl_{\mathrm{pt}}^{\,2}Z_{-1}$
& $(504,168,510,170,344,172)$ & $12$
& $\Bl_{\mathrm{pt}}^{\,2}Z_3$
& $(648,290,510,438,368,148)$ & $16$\\
\hline
$\Bl_{\mathrm{pt}}^{\,3}Z_{-1}$
& $(404,202,408,204,412,206)$ & $14$
& $Z_4$
& $(416,60,420,300,424,304)$ & $14$\\
\hline
$\Bl_{\mathrm{pt}}^{\,4}Z_{-1}$
& $(504,254,510,256,516,258)$ & $16$
& $\Bl_{\mathrm{pt}}Z_4$
& $(448,112,452,340,458,344)$ & $16$\\
\hline
$Z_1$
& $(720,72,436,292,294,74)$ & $8$
& $Z_5$
& $(504,72,510,364,516,368)$ & $16$\\
\hline
$\Bl_{\mathrm{pt}}Z_1$
& $(630,126,382,256,386,130)$ & $10$
& & & \\
\hline
\end{tabular}
\endgroup
\caption{Admissible labels realizing all $27$ diffeomorphism
 types for $Y_*$.}
\label{tab:fixed-p-27}
\end{table}

\subsection{The Casson invariant of
\texorpdfstring{$\Sigma(2,3,5,7,11,13)$}
{Sigma(2,3,5,7,11,13)}}
\label{app:casson}

Let $\lambda$ denote the Casson invariant of oriented
integral homology $3$-spheres.
Its overall sign depends on the orientation conventions
in Casson's intersection-theoretic definition.
We orient Seifert homology spheres as links of complex
surface singularities and use the convention
\[
 \lambda(\Sigma(2,3,5))=-1.
\]

Let $Y=\Sigma(2,3,5,7,11,13)$.
Enumerating the admissible labels gives $2285$
irreducible components, of which $180$ have real
dimension $6$.
Table~\ref{tab:casson-components} records their
diffeomorphism types.
Here $N(M)$ denotes the number of admissible labels
whose associated components are diffeomorphic to $M$.
The trivial representation is excluded.

\begin{table}[htbp]
\centering
\begingroup
\footnotesize
\setlength{\tabcolsep}{4pt}
\renewcommand{\arraystretch}{1.18}
\begin{tabular}{|c|c|c||c|c|c||c|c|c|}
\hline
$M$ & $N(M)$ & $\chi(M)$
& $M$ & $N(M)$ & $\chi(M)$
& $M$ & $N(M)$ & $\chi(M)$\\
\hline
$\{\mathrm{pt}\}$ & $374$ & $1$
& $\Bl_{\mathrm{pt}}^{\,4}Z_0$ & $4$ & $14$
& $Z_2$ & $3$ & $10$\\
\hline
$S^2$ & $980$ & $2$
& $\Bl_{\mathrm{pt}}^{\,5}Z_0$ & $1$ & $16$
& $\Bl_{\mathrm{pt}}Z_2$ & $16$ & $12$\\
\hline
$\CP^1\times\CP^1$ & $39$ & $4$
& $\Bl_{\mathrm{pt}}Z_{-1}$ & $3$ & $10$
& $\Bl_{\mathrm{pt}}^{\,2}Z_2$ & $22$ & $14$\\
\hline
$\CP^2$ & $38$ & $3$
& $\Bl_{\mathrm{pt}}^{\,2}Z_{-1}$ & $6$ & $12$
& $\Bl_{\mathrm{pt}}^{\,3}Z_2$ & $34$ & $16$\\
\hline
$\Bl_{\mathrm{pt}}\CP^2$ & $85$ & $4$
& $\Bl_{\mathrm{pt}}^{\,3}Z_{-1}$ & $2$ & $14$
& $Z_3$ & $2$ & $12$\\
\hline
$\Bl_{\mathrm{pt}}^{\,2}\CP^2$ & $282$ & $5$
& $\Bl_{\mathrm{pt}}^{\,4}Z_{-1}$ & $5$ & $16$
& $\Bl_{\mathrm{pt}}Z_3$ & $6$ & $14$\\
\hline
$\Bl_{\mathrm{pt}}^{\,3}\CP^2$ & $179$ & $6$
& $\Bl_{\mathrm{pt}}Z_1$ & $5$ & $10$
& $\Bl_{\mathrm{pt}}^{\,2}Z_3$ & $16$ & $16$\\
\hline
$\Bl_{\mathrm{pt}}^{\,4}\CP^2$ & $96$ & $7$
& $\Bl_{\mathrm{pt}}^{\,2}Z_1$ & $6$ & $12$
& $Z_4$ & $2$ & $14$\\
\hline
$\Bl_{\mathrm{pt}}^{\,5}\CP^2$ & $32$ & $8$
& $\Bl_{\mathrm{pt}}^{\,3}Z_1$ & $19$ & $14$
& $\Bl_{\mathrm{pt}}Z_4$ & $11$ & $16$\\
\hline
$\Bl_{\mathrm{pt}}^{\,3}Z_0$ & $5$ & $12$
& $\Bl_{\mathrm{pt}}^{\,4}Z_1$ & $9$ & $16$
& $Z_5$ & $3$ & $16$\\
\hline
\end{tabular}
\endgroup
\caption{Component types and their multiplicities
for $Y=\Sigma(2,3,5,7,11,13)$.}
\label{tab:casson-components}
\end{table}

By \cite{FS} and \cite[\S5]{KK}, the Casson invariant
in the chosen orientation is minus one half of the sum
of the Euler characteristics of the irreducible components.
Grouping the contributions by dimensions $0$, $2$, $4$,
and $6$, we obtain
\begin{equation}\label{eq:casson-six-example}
 \lambda(Y)
 =-\frac12\sum_M N(M)\chi(M)
 =-\frac12(374+1960+4022+2564)
 =-4460.
\end{equation}
This agrees with the Dedekind-sum formula in
\cite[\S2, equation~(2.2) and the following formula]{AMis},
which gives $-107040/24=-4460$.

\FloatBarrier
\end{document}